\documentclass[11pt]{article}
\usepackage[a4paper,margin=26mm]{geometry}
\usepackage{amsmath,amssymb,amsthm}
\usepackage{booktabs}
\usepackage{graphicx,caption}

\usepackage{hyperref}
\hypersetup{hidelinks}
\newtheorem{theorem}{Theorem}[section]
\theoremstyle{definition}
\newtheorem{assumption}{Assumption}[section]
\theoremstyle{plain}
\newtheorem{proposition}[theorem]{Proposition}

\newtheorem{lemma}[theorem]{Lemma}
\numberwithin{equation}{section}

\title{Finite-time ruin asymptotics in mixed-Poisson risk models with Bayesian premium adjustment}
\author{%
  Masashi Tomita\textsuperscript{a,}\thanks{Corresponding author.\newline
    \textit{Email addresses:}
    \href{mailto:ma-tomita@fuji.waseda.jp}{\texttt{ma-tomita@fuji.waseda.jp}} (M.~Tomita),
    \href{mailto:shimizu@waseda.jp}{\texttt{shimizu@waseda.jp}} (Y.~Shimizu).}%
  \qquad Yasutaka Shimizu\textsuperscript{b}\\[1em]
  \parbox{0.94\textwidth}{\centering\small
    \textsuperscript{a}\,Department of Pure and Applied Mathematics,\\
    Graduate School of Fundamental Science and Engineering, Waseda University,\\
    3-4-1 Okubo, Shinjuku-ku, Tokyo 169-8555, Japan\\[0.7em]
    \textsuperscript{b}\,Department of Applied Mathematics, Waseda University,\\
    3-4-1 Okubo, Shinjuku-ku, Tokyo 169-8555, Japan%
  }%
}
\date{}
\begin{document}
\maketitle
\begin{abstract}
We study finite-time ruin in a mixed Poisson model in which the premium rate is updated using the posterior mean of the claim intensity. We derive large-reserve asymptotic estimates for both heavy-tailed and light-tailed claims. For consistently varying claim size tails and a positive mixing intensity with finite mean, the asymptotic formula holds uniformly over horizons bounded away from zero. For light-tailed claims with a Gamma prior, we use an exponential martingale to change to a measure under which ruin occurs almost surely. We analyze the ruin time under this measure and then return to the original measure to obtain finite-time ruin asymptotics for horizons growing with the initial reserve. We also discuss a Gaussian mixture approximation.
A deterministic time change also extends these results to models with intensities with a known time-dependent factor.
\end{abstract}
compensator; mixing convergence.\par
\begingroup
\small
\setlength{\parindent}{0pt}
\setlength{\parskip}{4pt}

\par
\endgroup
\newpage
\section{Introduction}\label{sec:intro}
Ruin theory is an important field of non-life actuarial mathematics, with its origins in the work of Lundberg \cite{lundberg1903approximations}. In the classical Cram\'er--Lundberg model, the claim arrival process is a homogeneous Poisson process with constant intensity, and the premium rate is constant. We refer to this model as the classical model throughout the paper. Since the claim intensity in the classical model is a deterministic constant, it cannot represent systematic changes in claim frequency over time or uncertainty about the intensity itself. Two possible directions for extending the model to account for these features are to let the intensity be a deterministic function of time or a random variable that remains constant over time. Another extension of practical interest is to allow the premium rate to vary with claims experience. In this paper, we study finite-time ruin in a mixed Poisson model with such premium adjustments.

Several studies in ruin theory have considered models with a random claim intensity. Albrecher et al.\ \cite{albrecher2011explicit} investigate dependence among claim sizes and among claim interarrival times in risk models. Their examples include mixed Poisson models in which a common random intensity induces dependence among successive interarrival times. Landriault et al.\ \cite{landriault2012adaptive} also consider a mixed Poisson model with an unknown claim intensity. They compare a fixed premium rate with one that is adjusted according to the evolution of the surplus.

Another approach to premium adjustment is based on credibility theory. In the B\"uhlmann model, the credibility estimate is a weighted average of the collective mean and the sample mean for the individual risk. The weights are chosen to minimize the mean squared difference between this estimate and the posterior mean; see B\"uhlmann \cite{buhlmannExperienceCredibility}. Trufin and Loisel \cite{trufin2013ultimate} and Asmussen et al.\ \cite{asmussen2021risk} study the asymptotic behavior of ultimate ruin probabilities under credibility premium rules in discrete time. An early continuous-time study is due to B\"uhlmann \cite{buhlmann1972ruin}, who considers ruin in a mixed Poisson model with an unobserved claim intensity. The premium rate is proportional to a credibility estimate of the intensity based on its prior mean and the observed claim frequency.

Building on this work, Dubey \cite{dubey1977probabilite} studies several premium rules in a mixed Poisson model. Under one of these rules, the premium rate at each point in time is proportional to the posterior mean of the intensity given the history of the claim count process. Dubey shows that under this rule the ultimate ruin probability coincides with that in the classical model when the claim intensity is almost surely positive. The proof uses the fact that the integrals of the posterior mean of the intensity over successive interarrival times are independent exponential random variables with mean one. When premiums depend on claims experience, however, the total premium may differ according to whether premiums are adjusted for the portfolio as a whole or separately for smaller units within the portfolio. Tomita et al.\ \cite{tomita2022ruin} extend Dubey's model to a portfolio of $n$ premium adjustment units, adjusting the premium for each unit on the basis of its own claims history. Using the compensator and a time change based on Poisson reduction, they reformulate the exponential-increment result and show that the ultimate ruin probability for the entire portfolio also coincides with that in the classical model. The case $n=1$, in which premiums are adjusted and ruin risk is assessed for the portfolio as a whole, corresponds to the setting considered in this paper.

While these results on ultimate ruin probabilities are of theoretical interest, insurers also need to assess the probability of ruin over a finite time horizon. Under the posterior-mean premium rule, the compensator time change maps a fixed calendar-time horizon to a horizon that generally depends on the observed claim arrivals. Thus, although this time change yields equality of the ultimate ruin probabilities, it does not suffice to transfer the finite-time ruin results for the classical model to this setting.

We therefore study the asymptotic behavior of the finite-time ruin probability, as the initial reserve tends to infinity, in Dubey's mixed Poisson model with the posterior-mean premium rule. We adapt different methods developed for the classical model according to whether claim sizes are heavy-tailed or light-tailed.

For heavy-tailed claims, Tang's \cite{tang2004asymptotics} theorem for the renewal risk model yields an asymptotic formula for the finite-time ruin probability in the classical model. Under a positive safety loading and consistent variation of the claim size tail, the formula involves an integral of this tail and holds uniformly over all positive finite horizons. In our mixed Poisson model, we retain these assumptions and take the random intensity to be positive with finite mean. Following Tang's proof, we separate fluctuations in claim sizes from those in accumulated premiums and use the one big jump principle to evaluate the contribution of claim sizes to ruin. We obtain a relative asymptotic formula that holds uniformly over finite horizons $t\ge t_0$ for each fixed $t_0>0$. The leading term is the average of the classical tail integral over the distribution of the intensity.

For light-tailed claims, Segerdahl's \cite{segerdahl1955when} normal approximation (see Asmussen and Albrecher \cite{asmussen2010ruin}) applies in the classical model under the Cram\'er conditions. It approximates the finite-time ruin probability for horizons near a deterministic central time proportional to the initial reserve. In our mixed Poisson model, we assume a Gamma prior for the claim intensity and adapt the change-of-measure argument used to derive Segerdahl's approximation (see Asmussen and Albrecher \cite{asmussen2010ruin}, Chapter~V, Section~4a). Under the tilted measure, the reference time for ruin is random and grows more slowly than the central time in the classical model. The suitably scaled fluctuations of the ruin time around this random reference time converge in distribution to a Gaussian mixture. We use this result to derive a Gaussian mixture approximation for the finite-time ruin probability under the original measure.

We assess the accuracy of approximations based on the asymptotic results obtained in this paper by comparison with Monte Carlo simulations. In the heavy-tail examples, relative approximation errors tended to be smaller for heavier claim size tails. Moreover, even when the asymptotic formulas coincide, higher ruin probabilities were observed in our model, where premiums are adjusted using the posterior mean, than when the random intensity is known from the outset. In the light-tail examples, the Gaussian mixture approximation had smaller errors than the first-order approximation when the horizon increased with the initial reserve in accordance with the theorem. For fixed horizons, however, relative accuracy tended to deteriorate as the initial reserve increased, both for the Gaussian mixture approximation in our model and for Segerdahl's approximation in the classical model.

Next, we consider extensions to cases where the intensity varies over time. We consider a model with a deterministic time-dependent intensity and a model in which this intensity is multiplied by a random variable. When the premium rate incorporates the same deterministic factor, a time change based on the inverse of its cumulative integral reduces these models to the classical and mixed Poisson models, respectively, and the corresponding finite-time ruin asymptotics follow by substituting the transformed horizon.

The remainder of the paper is organized as follows. Section~\ref{sec:model} defines the model and notation. Section~\ref{sec:results} states the main results, treating heavy-tailed claims in Section~\ref{sec:heavy} and light-tailed claims with a Gamma prior in Section~\ref{sec:gamma}. Each subsection concludes with a proof outline. Section~\ref{sec:gamma} also states the intermediate results used to prove Theorem~\ref{thm:gamma-main}. Section~\ref{sec:numerical} evaluates the approximations numerically. Section~\ref{sec:discussion} develops the extensions with deterministic time dependence, discusses the theoretical and numerical findings, outlines further extensions and summarizes the main conclusions. Appendix~\ref{sec:proof-heavy} contains the proof of Theorem~\ref{claim:heavy}. Appendices~\ref{sec:tilt-basic}--\ref{sec:gamma-fluctuations} establish the intermediate results used in Appendix~\ref{sec:gamma-return} to prove Theorem~\ref{thm:gamma-main}.

\section{Model and notation}\label{sec:model}
\subsection{Model}
On a probability space $(\Omega,\mathcal F,P)$, we define the surplus process by
\begin{equation*}
 U_t:=u+\int_0^t c(s)\,ds-\sum_{k=1}^{N_t}X_k,\qquad t\ge0,
\end{equation*}
where $u\ge0$ is the initial reserve, $c=(c(t))_{t\ge0}$ is the premium rate process, $N_t$ is the number of claims up to time $t$, and $X_k$ is the size of the $k$th claim. We write $E$ for expectation under $P$; throughout the paper, an expectation without a subscript is taken under $P$.

Let $\Lambda$ be a random variable with distribution $G$. Throughout the paper, assume that $\Lambda>0$ almost surely and $E[\Lambda]<\infty$. Conditional on $\Lambda=\lambda$, the claim count process $N=(N_t)_{t\ge0}$ is a homogeneous Poisson process with intensity $\lambda$. The claim sizes $(X_k)_{k\ge1}$ are independent and identically distributed positive random variables with common distribution function $F$ and finite mean $\mu:=E[X_1]$. Moreover, suppose that the claim sizes are independent of $(\Lambda,N)$.

Letting $\mathcal F_t^N:=\sigma(N_s:0\le s\le t)$ denote the observed count history, we define the premium rate process by
\begin{equation*}
 c(t):=(1+\theta)\mu E[\Lambda\mid\mathcal F_t^N],
\end{equation*}
where $\theta>0$ is the safety loading. The latent intensity $\Lambda$ is not observed. This is Dubey's \cite{dubey1977probabilite} Bayesian premium model (see Sections~1.2(a) and~2), with mean claim size $\mu$ retained explicitly.

We define the finite-time ruin probability by
\begin{equation}\label{eq:ruin}
 \psi(u,t):=P(\tau_u\le t),\qquad u,t\ge0,
\end{equation}
where $\tau_u:=\inf\{t\ge0:U_t<0\}$ is the time of ruin. We use the convention $\inf\varnothing=\infty$.

\subsection{Notation and tools for the analysis}\label{sec:model-tools}
We write the aggregate claims and the risk process as
\begin{equation*}
 S_t:=\sum_{k=1}^{N_t}X_k,\qquad R_t:=u-U_t=S_t-\int_0^t c(s)\,ds.
\end{equation*}
We denote by $D_u$ the deficit at ruin:
\begin{equation*}
 D_u:=R_{\tau_u}-u\quad\text{on }\{\tau_u<\infty\}.
\end{equation*}
For stochastic process arguments, let $\mathcal F_t$ denote the sigma-field generated by the count history up to time $t$ and the sizes of the claims observed by that time. The ruin time $\tau_u$ is a stopping time with respect to the filtration $(\mathcal F_t)_{t\ge0}$. The latent intensity $\Lambda$ is not included in the initial information. We write $\mathcal F_\infty:=\sigma(\bigcup_{t\ge0}\mathcal F_t)$ for the sigma-field generated by the full observed history. Since the claim sizes are independent of $(\Lambda,N)$, additionally observing the sizes of past claims does not change the posterior mean of $\Lambda$ given the claim count history.

Following the compensator formulation in Tomita et al.\ \cite{tomita2022ruin}, define the process $A=(A_t)_{t\ge0}$ by
\begin{equation*}
 A_t:=\int_0^t E[\Lambda\mid\mathcal F_s^N]\,ds.
\end{equation*}
The process $A$ is the compensator of $N$ under $P$, and the risk process can be written as $R_t=S_t-(1+\theta)\mu A_t$.

Let $T_k$ be the $k$th claim epoch, with $T_0:=0$, and define $I_k:=A_{T_k}-A_{T_{k-1}}$. The exponential-increment result is already given by Dubey \cite{dubey1977probabilite} (see Theorem~1). We use the compensator formulation of Tomita et al.\ \cite{tomita2022ruin} (see Lemma~1): the increments are independent and identically distributed exponential random variables with mean one, independent of the claim sizes. Thus, in this setting,

\begin{equation*}
 U_{T_k}=u+\sum_{i=1}^k\{(1+\theta)\mu I_i-X_i\}.
\end{equation*}

Since the $I_i$ are independent unit-mean exponential variables and are independent of the sequence of claim sizes, the embedded surplus has the same law as in the classical compound Poisson model with unit claim intensity, premium rate $(1+\theta)\mu$ and claim size distribution $F$. Ruin can occur only at claim epochs, so the ultimate ruin probabilities of the two models coincide.

For comparison, consider the classical model with fixed claim intensity $\lambda>0$, constant premium rate $(1+\theta)\mu\lambda$, and claim size distribution $F$, with claim sizes independent of the Poisson claim count process. We denote its probability of ruin by time $t$ from initial reserve $u$ by $\psi_{\mathrm{cl}}(u,t;\lambda)$.

\subsection*{General notation}\label{sec:notation-conventions}
We write $E$ for expectation under $P$ and $E_Q$ for expectation under $Q$.
We denote the indicator of an event $B$ by $\mathbf1_B$.
We write $\xrightarrow{P\textnormal{-a.s.}}$ for almost sure convergence under $P$,
$\xrightarrow{P}$ for convergence in probability, and $\xrightarrow{\textnormal{d-}P}$ for convergence in distribution under $P$.
We use the same conventions under $Q$, with $Q$ in place of $P$.

\begin{itemize}
\item For a distribution function $F$, we write $\bar F:=1-F$ for its tail.
\item We write $\Gamma(\alpha,\beta)$ for the Gamma distribution with shape $\alpha>0$, rate $\beta>0$, and density $\beta^\alpha x^{\alpha-1}e^{-\beta x}/\Gamma(\alpha)$ for $x>0$ (zero elsewhere).
\item For a random variable $X$ and a sub-$\sigma$-field $\mathcal H$, we write
$X\mid\mathcal H\overset{P}{\sim}F_{\mathcal H}$ if $F_{\mathcal H}$ is a version of the conditional distribution function of $X$ given $\mathcal H$ under $P$. For conditioning on $Y$, we take $\mathcal H=\sigma(Y)$.
\item As $x\to\infty$, for deterministic functions $f$ and $g$ with $g(x)>0$ eventually,
we write $f(x)\sim g(x)$ if $f(x)/g(x)\to1$, $f(x)=o(g(x))$ if $f(x)/g(x)\to0$,
and $f(x)=O(g(x))$ if $|f(x)|/g(x)$ remains bounded.
In the ruin asymptotics the variable is the initial reserve $u\to\infty$.
The same definitions apply as $x\downarrow0$, with $g(x)>0$ for all sufficiently small $x>0$.
\item For $p\ge1$ and $X_n,X\in L^p(P)$, we write $X_n\xrightarrow{L^p(P)}X$ if $E[\lVert X_n-X\rVert^p]\to0$, where $\lVert\cdot\rVert$ is the Euclidean norm (absolute value for scalars).
\item For a $\sigma$-field $\mathcal F$ and a random variable or vector $X$ independent of $\mathcal F$, we write $X_n\xrightarrow{\mathcal F\textnormal{-mixing},P}X$ if
\[
 E[Hf(X_n)]\to E[H]E[f(X)]
\]
for every bounded $\mathcal F$-measurable $H$ and every bounded continuous $f$.
If necessary, we define $X$ on an extension preserving the original joint law and retain the notation $P$ and $E$.
\item For locally square-integrable local martingales $M$ and $N$, their predictable quadratic covariation $\langle M,N\rangle$ is the unique predictable process of finite variation starting at zero such that $MN-\langle M,N\rangle$ is a local martingale. We write $\langle M\rangle:=\langle M,M\rangle$.
\end{itemize}

\section{Results}\label{sec:results}

\subsection{Heavy-tailed claims}\label{sec:heavy}
In addition to the common conditions of Section~\ref{sec:model}, we impose the following assumption throughout this section.
We first recall Tang's result for the renewal model under this tail condition and its application to the classical compound Poisson model, then state the result for our mixed Poisson model.
\begin{assumption}\label{ass:consistent-variation}
The tail $\bar F$ of the claim size distribution $F$ is consistently varying; that is,
\begin{equation}\label{eq:cv}
 \lim_{y\uparrow1}\limsup_{x\to\infty}
 \frac{\bar F(yx)}{\bar F(x)}=1.
\end{equation}
\end{assumption}
This property is also called intermediate regular variation; see Cline \cite{cline1994intermediate} and Foss et al.\ \cite{foss2013introduction}. We use the formulation in Tang \cite{tang2004asymptotics} (see Section~2).

The result of Tang \cite{tang2004asymptotics} (see Theorem~3.1) concerns a renewal risk model whose counting process has nonnegative, independent and identically distributed interarrival times, independent of the claim sizes. The claim sizes are independent and identically distributed with distribution $F$ and finite mean $\mu$, and the constant premium rate satisfies the positive safety loading condition. Write $\psi_{\mathrm{renewal}}(u,t)$ for its probability of ruin by time $t$ from initial reserve $u$. Under Assumption~\ref{ass:consistent-variation} and the interarrival-time moment condition specified in Tang's theorem, $\psi_{\mathrm{renewal}}(u,t)$ is asymptotic to $b^{-1}\int_u^{u+bM(t)}\bar F(x)\,dx$ as $u$ tends to infinity, uniformly over finite horizons $t$ with $M(t)>0$. Here $b>0$ is the expected net income per claim, and $M(t)$ is the expected number of claims up to time $t$; the detailed conditions are given in the cited theorem.

The proof of this theorem uses a uniform asymptotic estimate for random walk maxima that Tang \cite{tang2004uniform} obtained in a separate paper. The starting point for that study was an estimate by Korshunov \cite{korshunov2002large} for the maximum of a random walk with negative mean, uniform in the number of steps under suitable tail conditions. Tang considered a random walk observed up to a number of steps determined by an independent counting process and obtained an estimate uniform over time horizons under conditions on the increment tail and the counting process.

The classical model defined in Section~\ref{sec:model-tools} satisfies the conditions of Tang's Theorem~3.1. Applying Tang's theorem to its ruin probability $\psi_{\mathrm{cl}}(u,t;\lambda)$ gives
\begin{equation*}
 \psi_{\mathrm{cl}}(u,t;\lambda)
 \sim g_{u,t}(\lambda),
 \qquad u\to\infty,
\end{equation*}
where, for fixed $u,t$, we define the function of $\lambda$ by $g_{u,t}(\lambda):=\frac{1}{\theta\mu}\int_u^{u+\theta\mu\lambda t}\bar F(x)\,dx$.
The asymptotic relation holds uniformly over finite $t>0$, for each fixed $\lambda>0$.

For our mixed Poisson model, the corresponding integral is averaged over the distribution of the intensity $\Lambda$, as follows.

\begin{theorem}\label{claim:heavy}
Under Assumption~\ref{ass:consistent-variation}, define
\begin{equation}\label{eq:heavy-source}
 B(u,t):=\frac{1}{\theta\mu}
 \int_{(0,\infty)}\int_u^{u+\theta\mu\lambda t}\bar F(x)\,dx\,dG(\lambda).
\end{equation}
For every fixed $t_0>0$,
\begin{equation*}
 \psi(u,t)=B(u,t)\{1+o(1)\},\qquad u\to\infty.
\end{equation*}
Here the $o(1)$ term is uniform over finite $t\ge t_0$.
\end{theorem}

The leading term in the theorem is the average of Tang's approximation for a fixed intensity over the distribution of $\Lambda$ and can be written as $B(u,t)=E[g_{u,t}(\Lambda)]$.

For fixed $u,t>0$, the right derivative of $g_{u,t}$ is $t\bar F(u+\theta\mu\lambda t)$, which is nonincreasing in $\lambda$. Hence $g_{u,t}$ is concave. Jensen's inequality therefore gives
\[
 B(u,t)=E[g_{u,t}(\Lambda)]\le g_{u,t}(E[\Lambda]).
\]
The right-hand side is Tang's approximation for the classical model with fixed intensity $E[\Lambda]$ and premium rate $(1+\theta)\mu E[\Lambda]$.

For each fixed $t>0$, we further obtain
\[
 \psi(u,t)\sim tE[\Lambda]\bar F(u),\qquad u\to\infty.
\]
This follows from Theorem~\ref{claim:heavy} and the limit $B(u,t)/\bar F(u)\to tE[\Lambda]$, obtained by dominated convergence using the long-tailedness of $F$ and $E[\Lambda]<\infty$. See \eqref{eq:heavy-fixed} in Appendix~\ref{sec:proof-heavy} for the derivation. This simplified formula applies to fixed horizons and, unlike the asymptotic formula involving the integral approximation $B(u,t)$, does not hold uniformly over all finite $t\ge t_0$.

\subsubsection*{Outline of the proof of Theorem~\ref*{claim:heavy}}
We defer the full proof of Theorem~\ref{claim:heavy} to Appendix~\ref{sec:proof-heavy} and outline the main ideas here. The key step is to separate fluctuations in claim sizes from fluctuations in the premiums accumulated between successive claims. This separation allows us to condition on the latent intensity only when estimating the contribution of claim sizes. Conditional on $\Lambda=\lambda$, the estimate of Tang \cite{tang2004asymptotics} stated in Lemma~\ref{lem:heavy-mixing} gives the leading terms. We integrate these estimates over the distribution of $\Lambda$. For the premiums, we work under $P$ without conditioning on $\Lambda$, since conditioning on $\Lambda$ need not preserve the exponential law of the compensator increments. Lemma~\ref{lem:heavy-errors} shows that the contribution of these fluctuations is asymptotically negligible relative to the leading terms, uniformly over $t\ge t_0$ for each fixed $t_0>0$. Lemma~\ref{lem:heavy-comparison} compares the leading terms with $B(u,t)$.

\subsection{Light-tailed claims with a Gamma prior}\label{sec:gamma}\label{sec:gamma-main}
We first recall Segerdahl's normal approximation for the classical model in the formulation presented by Asmussen and Albrecher. We then present the results for our model with a Gamma prior.

Define the moment generating function of the claim size by $M_X(z):=E[e^{zX_1}]$ wherever this expectation exists.
\begin{assumption}\label{ass:light-claims}
There exists $\gamma>0$ satisfying
\begin{equation*}
 M_X(\gamma)-1-(1+\theta)\mu\gamma=0.
\end{equation*}
For this $\gamma$, $M_X''(\gamma)=E[X_1^2e^{\gamma X_1}]<\infty$.
\end{assumption}

In the classical compound Poisson model, this positive solution is the coefficient for which exponentiating the scaled risk process yields a martingale under the original probability measure. It is called the adjustment coefficient, and we use the same terminology here.

For the classical model defined in Section~\ref{sec:model-tools}, we now take $\lambda=1$ and denote its ruin time by $\tau_u^{(0)}$. Write $Q_{\mathrm{cl}}$ for the exponentially tilted measure for this classical model, with adjustment coefficient $\gamma$ from Assumption~\ref{ass:light-claims}. Under $Q_{\mathrm{cl}}$, the claim intensity is $M_X(\gamma)$ and the claim size distribution is $e^{\gamma x}F(dx)/M_X(\gamma)$.

Under $Q_{\mathrm{cl}}$, the drift of the risk process per unit of calendar time is the positive constant
\[
 a:=M_X'(\gamma)-(1+\theta)\mu.
\]
Applying the result of Asmussen and Albrecher \cite{asmussen2010ruin} (see Chapter~V, Proposition~4.2) to the tilted parameters gives the following first-order asymptotic for the ruin time
\[
 \frac{\tau_u^{(0)}}{u}\xrightarrow{\mathrm{a.s.},Q_{\mathrm{cl}}}\frac1{a},
 \qquad u\to\infty.
\]
Set $\omega_0^2:=M_X''(\gamma)/a^3$. For the finite-time ruin probability under the original measure, Segerdahl's \cite{segerdahl1955when} normal approximation is stated in the following form by Asmussen and Albrecher \cite{asmussen2010ruin} (see Chapter~V, Corollary~4.3). Their proof uses a change of measure and is based largely on the argument of Siegmund \cite{siegmund1975time}. For every fixed $y\in\mathbb R$,
\[
 e^{\gamma u}\psi_{\mathrm{cl}}\!\left(u,u/a+y\omega_0\sqrt u;1\right)
 \to \frac{\theta\mu}{a}\Phi(y),\qquad u\to\infty.
\]
Here $\Phi$ is the standard normal distribution function and $\omega_0>0$. The classical ultimate ruin probability $\psi_{\mathrm{cl}}(u,\infty;1)$ is asymptotic to $\frac{\theta\mu}{a}e^{-\gamma u}$ as $u$ tends to infinity.

\subsubsection*{Main result}
We next consider light-tailed claims in our mixed Poisson model. We assume a Gamma prior for the claim intensity. In this case, the posterior mean also coincides with the B\"uhlmann credibility estimator (see Dubey \cite{dubey1977probabilite}, Section~5).

\begin{assumption}\label{ass:gamma-prior}
Under the original measure $P$, the claim intensity $\Lambda$ has the Gamma distribution $\Gamma(\alpha,\beta)$, where $\alpha,\beta>0$.
\end{assumption}

Under Assumption~\ref{ass:gamma-prior}, the claim arrival process $N$ is a negative binomial process: for each $t>0$, $N_t$ has a negative binomial distribution under $P$ with shape parameter $\alpha$ and success probability $\beta/(\beta+t)$.

Following Dubey \cite{dubey1977probabilite} (see Section~5), we write the posterior mean under $P$ as
\begin{equation}\label{eq:posterior}
 E[\Lambda\mid\mathcal F_t^N]=\frac{\alpha+N_t}{\beta+t}.
\end{equation}

In the mixed Poisson model, $Z_t:=e^{\gamma R_t}$ is a local $P$-martingale. Under the Gamma assumption, it is a true $P$-martingale on every finite time interval. We define the tilted measure $Q$ by its finite-time restrictions

\begin{equation}\label{eq:density}
 \left.\frac{dQ}{dP}\right|_{\mathcal F_t}=Z_t.
\end{equation}
The left-hand side denotes the Radon--Nikodym derivative of the restriction of $Q$ to $\mathcal F_t$ with respect to the restriction of $P$ to $\mathcal F_t$.

For infinite-horizon statements, we use a probability measure $Q$ on the canonical observed marked path space whose restriction to each $\mathcal F_t$ agrees with the measure specified by \eqref{eq:density}.

Define the normalizing constant $m:=M_X(\gamma)$ for the claim size distribution under $Q$, which is given by $F_\gamma(dy):=\frac{e^{\gamma y}}{m}F(dy)$. Its first and second raw moments are $\mu_1^Q:=\int_0^\infty y\,F_\gamma(dy)=\frac{M_X'(\gamma)}{m}$ and $\mu_2^Q:=\int_0^\infty y^2\,F_\gamma(dy)=\frac{M_X''(\gamma)}{m}$, respectively. The superscript $Q$ denotes moments under $F_\gamma$, and the subscript gives the order.

In the mixed Poisson model under $Q$, the same constant $a$ gives the drift of $R_t$ per unit increase in $A_t$. In terms of the tilted mean $\mu_1^Q$,
\begin{equation*}
 a=M_X'(\gamma)-(1+\theta)\mu=m\mu_1^Q-(1+\theta)\mu.
\end{equation*}
Assumption~\ref{ass:light-claims} implies $m>1$ and $a>0$. The process $R_t-aA_t$ is a $Q$-martingale. On the time scale of the compensator, the first-order approximation to the ruin time is $u/a$. We refer to $u/a$ as the central ruin time on this scale.

Let $C$ denote the almost sure limit under $Q$ of $A_t/(t+\beta)^m$ as $t\to\infty$. Under $Q$, $C$ has the Gamma distribution $\Gamma(\alpha,m\beta^m)$.

Write $\psi_\infty(u):=P(\tau_u<\infty)$ for the ultimate ruin probability.
By Section~\ref{sec:model-tools} and the classical Cram\'er estimate recalled above,
\[
 \psi_\infty(u)=\psi_{\mathrm{cl}}(u,\infty;1)
 \sim \frac{\theta\mu}{a}e^{-\gamma u},\qquad u\to\infty.
\]
Let $D_\infty$ have the limiting distribution of the overshoot $D_u$ under $Q$ as $u\to\infty$.
The constant $\theta\mu/a$ also admits an overshoot representation.
Indeed, letting $t\to\infty$ in the change-of-measure identity \eqref{eq:return} below gives
$e^{\gamma u}\psi_\infty(u)=E_Q[e^{-\gamma D_u}]$, since ruin occurs $Q$-almost surely.
By \eqref{eq:renewal-overshoot}, the right-hand side converges to $E_Q[e^{-\gamma D_\infty}]=\theta\mu/a$.
The following theorem gives two approximations to the finite-horizon correction factor $\psi(u,t_u)/\psi_\infty(u)=P(\tau_u\le t_u\mid\tau_u<\infty)$.

\begin{theorem}\label{thm:gamma-main}
Under Assumptions~\ref{ass:light-claims} and~\ref{ass:gamma-prior}, let $t_u$ be deterministic horizons satisfying
\[
 t_u/u^{1/m}\to d\in(0,\infty),\qquad u\to\infty.
\]
Then the following statements hold.
\noindent\textup{(i) Leading-order limit.}
\begin{equation}\label{eq:gamma-main-leading}
 \psi(u,t_u)=\psi_\infty(u)\left\{Q\!\left(C>\frac1{ad^m}\right)+o(1)\right\},\qquad u\to\infty.
\end{equation}
\noindent\textup{(ii) Gaussian mixture formula.}
\begin{equation}\label{eq:gamma-main-gaussian}
 \psi(u,t_u)=\psi_\infty(u)\left\{E_Q\!\left[\Phi\!\left(\frac{aC(t_u+\beta)^m-u}{\sigma\sqrt u}\right)\right]+o(1)\right\},\qquad u\to\infty.
\end{equation}
Here $\Phi$ denotes the standard normal distribution function, and $\sigma$ is the positive square root of $\sigma^2:=\frac1a\left(m\mu_2^Q-2a\mu_1^Q+\frac{2a^2}{m}\right)>0$.

\end{theorem}

Since $C$ has a continuous Gamma distribution under $Q$, the Gaussian correction factor in \textup{(ii)} converges by bounded convergence to $Q(C>1/(ad^m))>0$.
Thus, by the Cram\'er estimate for $\psi_\infty(u)$, as $u\to\infty$,
\[
\begin{aligned}
 \psi(u,t_u)
 &\sim \frac{\theta\mu}{a}e^{-\gamma u}\,
 Q\!\left(C>\frac{1}{ad^m}\right)\\
 &\sim \frac{\theta\mu}{a}e^{-\gamma u}\,
 E_Q\!\left[\Phi\!\left(\frac{aC(t_u+\beta)^m-u}{\sigma\sqrt u}\right)\right].
\end{aligned}
\]

Part \textup{(i)} uses the limiting probability that, after transforming $t_u$ to the time scale of the compensator using $C$, the resulting time exceeds the central ruin time. Part \textup{(ii)} additionally incorporates the Gaussian fluctuations of the ruin time around this central time.

\subsubsection*{Outline of the proof of Theorem~\ref*{thm:gamma-main} and intermediate results}\label{sec:tilt}
We defer the full proof of Theorem~\ref{thm:gamma-main} to Appendices~\ref{sec:tilt-basic}--\ref{sec:gamma-return}. Here we outline the argument and state the intermediate results (Propositions~\ref{prop:tilt}--\ref{prop:three-stage}).

We first study the ruin time under the tilted measure $Q$ and then return to $P$. In the classical model with unit claim intensity, the drift under the tilted measure is $a$ per unit of calendar time. Here it is $a$ per unit increase in the random compensator $A_t$. We therefore need to determine how $A_t$ grows under $Q$. The first two propositions justify the change of measure in \eqref{eq:density} and identify the compensator under $Q$.

\begin{proposition}\label{prop:tilt}
The process $Z_t=e^{\gamma R_t}$ is a true $P$-martingale.
\end{proposition}

The marked claim measure $\mathcal N$ is defined by $\mathcal N((0,t]\times B):=\sum_{k=1}^{N_t}\mathbf1_{\{X_k\in B\}}$ for $t\ge0$ and Borel sets $B\subset(0,\infty)$.

\begin{proposition}\label{prop:martingales}
Under $Q$, the compensator of $\mathcal N$ is
\begin{equation}\label{eq:compensators}
 \nu^Q(dt,dy)=e^{\gamma y}F(dy)\,dA_t.
\end{equation}
\end{proposition}

By \eqref{eq:compensators}, the martingale parts of $N$ and $R$ under $Q$ are given by
\begin{equation*}
 \widetilde N_t:=N_t-m A_t,\qquad L_t:=R_t-aA_t.
\end{equation*}
Appendix~\ref{sec:tilt-basic} proves Propositions~\ref{prop:tilt} and~\ref{prop:martingales} and derives the predictable quadratic variations and covariation of $\widetilde N$ and $L$.

The decomposition $R_t=aA_t+L_t$ reduces the first-order analysis of $R_t$ to the growth of $A_t$ and a bound on $L_t$. The next proposition establishes the existence and distribution of the random coefficient $C$ in Theorem~\ref{thm:gamma-main}.

\begin{proposition}\label{prop:clock}
Under Assumptions~\ref{ass:light-claims} and~\ref{ass:gamma-prior}, let $C_t:=A_t/(t+\beta)^m$. Then

\begin{equation}\label{eq:clock-exact}
 C_t=\int_0^t\frac{\alpha+\widetilde N_s}{(s+\beta)^{1+m}}\,ds.
\end{equation}
Moreover,
\begin{equation}\label{eq:clock-limit}
 C_t\xrightarrow{Q\textnormal{-a.s.}} C\in(0,\infty),\qquad t\to\infty,
\end{equation}
where $C$ is a random variable with the Gamma distribution with shape parameter $\alpha$ and rate parameter $m\beta^m$ under $Q$:
\begin{equation}\label{eq:c-law}
 C\overset{Q}{\sim}\Gamma\!\left(\alpha,m\beta^{m}\right).
\end{equation}
For any $(\mathcal F_t)_{t\ge0}$-stopping time $U$ that is finite $Q$-almost surely, we have
\begin{equation}\label{eq:conditional-gamma}
 mC(\beta+U)^m\mid\mathcal F_U
 \overset{Q}{\sim}\Gamma(\alpha+N_U,1).
\end{equation}
\end{proposition}

Since $\langle L\rangle_t$ is proportional to $A_t$ and $A_t\to\infty$ $Q$-almost surely by Proposition~\ref{prop:clock}, we obtain the strong law $L_t/A_t\to0$ $Q$-almost surely as $t\to\infty$. Together with the limit of $A_t/(t+\beta)^m$, this gives the first-order behavior of $R$ and its passage time.

\begin{proposition}\label{thm:localization}
Under Assumptions~\ref{ass:light-claims} and~\ref{ass:gamma-prior},

\begin{equation}\label{eq:r-first-order}
 \frac{R_t}{aC(t+\beta)^m}\xrightarrow{Q\textnormal{-a.s.}}1,\qquad t\to\infty,
\end{equation}
and
\begin{equation*}
 \frac{\tau_u}{u^{1/m}}\xrightarrow{Q\textnormal{-a.s.}}(aC)^{-1/m},\qquad u\to\infty.
\end{equation*}
\end{proposition}

In particular, $Q(\tau_u<\infty)=1$ for every $u\ge0$. Appendix~\ref{sec:gamma-first-order} constructs $Q$ on $\mathcal F_\infty$ and proves Propositions~\ref{prop:clock} and~\ref{thm:localization}.

Two sources of uncertainty contribute to the fluctuations around the random reference time $(u/(aC))^{1/m}-\beta$. One is the variation in the observed claim process up to ruin. The other is the remaining uncertainty in $C$ given $\mathcal F_{\tau_u}$, described by \eqref{eq:conditional-gamma} with $U=\tau_u$. We use the constant $\sigma$ from Theorem~\ref{thm:gamma-main}\textup{(ii)} to normalize their combined effect.

\begin{proposition}\label{prop:reference-clt}
Under Assumptions~\ref{ass:light-claims} and~\ref{ass:gamma-prior},
\begin{equation}\label{eq:target-time-clt}
 G_u:=\frac{aC(\tau_u+\beta)^m-u}{\sigma\sqrt u}
 \xrightarrow{\mathcal F_\infty\textnormal{-mixing},Q}\zeta,\qquad u\to\infty.
\end{equation}
Here $\zeta$ is a standard normal variable independent of $\mathcal F_\infty$, defined on an extension of the probability space as in \hyperref[sec:notation-conventions]{General notation}.
\end{proposition}

Appendix~\ref{sec:gamma-fluctuations} proves Proposition~\ref{prop:reference-clt}. Since $C$ is $\mathcal F_\infty$-measurable, $(C,G_u)$ converges in distribution under $Q$ to $(C,\zeta)$, with independent limits. The return to $P$ also involves the overshoot $D_u$ through the following identity.

\begin{proposition}\label{prop:return}
For every finite deterministic $t$, the change of measure in \eqref{eq:density} gives
\begin{equation}\label{eq:return}
 P(\tau_u\le t)=e^{-\gamma u}E_Q\!\left[e^{-\gamma D_u}\mathbf1_{\{\tau_u\le t\}}\right].
\end{equation}
\end{proposition}

Mixing convergence in Proposition~\ref{prop:reference-clt} gives joint convergence with any fixed $\mathcal F_\infty$-measurable random variable. Since $D_u$ itself varies with $u$, we need an additional argument to separate the overshoot weight from the indicator in \eqref{eq:return} as $u\to\infty$.

\begin{proposition}\label{prop:three-stage}
Under Assumptions~\ref{ass:light-claims} and~\ref{ass:gamma-prior}, define $G_u$ by \eqref{eq:target-time-clt}. Then
\begin{equation*}
 (C,G_u,D_u)\xrightarrow{\textnormal{d-}Q}(C,\zeta,D_\infty),\qquad u\to\infty.
\end{equation*}
The variable $\zeta$ has the standard normal distribution, and the three components of the limit are independent. Here $D_\infty$ is the renewal overshoot specified in \eqref{eq:renewal-overshoot}, and $\kappa_\gamma:=E_Q[e^{-\gamma D_\infty}]$. For every bounded continuous $f$ on $(0,\infty)\times\mathbb R$,
\begin{equation*}
 E_Q[e^{-\gamma D_u}f(C,G_u)]-
 \kappa_\gamma E_Q[f(C,G_u)]\to0,\qquad u\to\infty.
\end{equation*}
\end{proposition}

Appendix~\ref{sec:gamma-return} proves Propositions~\ref{prop:return} and~\ref{prop:three-stage}. For part~\textup{(i)} of Theorem~\ref{thm:gamma-main}, the first-order limit of $\tau_u/u^{1/m}$ reduces the deadline condition in \eqref{eq:return} to $C>1/(ad^m)$ in the limit. The joint limit of $(C,D_u)$ separates this event from the overshoot weight. Since $e^{\gamma u}\psi_\infty(u)\to\kappa_\gamma$, the overshoot factor cancels in the limiting ratio. Proposition~\ref{prop:reference-clt} motivates the Gaussian approximation in part~\textup{(ii)}. Its stated $o(1)$ error follows because the Gaussian weight converges $Q$-almost surely to $\mathbf1_{\{C>1/(ad^m)\}}$. Section~\ref{sec:numerical} compares the two approximations at finite reserves.

\section{Numerical examples}\label{sec:numerical}
\begingroup\small
\captionsetup{font=footnotesize,skip=3pt,hypcap=false}
\setlength{\abovedisplayskip}{5pt}\setlength{\belowdisplayskip}{5pt}
Throughout the numerical examples, we set $\theta=0.3$ and $\mu=1$. For models with a random intensity, we assume that $\Lambda$ has the Gamma distribution $\Gamma(20,1)$; the classical benchmark uses the fixed intensity $\lambda=20$. We use 70 million paths per setting. Time is measured in years, with an expected annual claim count of 20. The expected number of claims up to time $t$ is therefore $20t$. Monte Carlo estimates of the ruin probabilities, denoted by $\widehat\psi$, provide the numerical benchmarks for the approximations.
\subsection{Heavy-tailed claims}\label{sec:num-heavy}
The approximation $B(u,t)$ in Theorem~\ref{claim:heavy}, defined by \eqref{eq:heavy-source}, gives the leading-order approximation to the probability of ruin caused by one big jump. The accumulation of fluctuations in small and medium-sized claims and fluctuations in premium income are asymptotically negligible relative to the leading term, but may affect ruin probabilities at finite reserves. We examine how approximation accuracy at finite initial reserves varies with the heaviness of the claim size tail.

Set $T=1$ and use mean-one Pareto I claims with tail indices $p=1.5,3,5$ and lower endpoint $x_{\min}=(p-1)/p$. Intensities, arrival times and claims are simulated directly under $P$, and ruin probabilities are estimated by the proportion of paths on which ruin occurs. Across all numerical examples in this subsection, the maximum relative standard error (RSE) of the estimated ruin probabilities is about 3.5\%.
\begin{center}
\includegraphics[width=.43\linewidth]{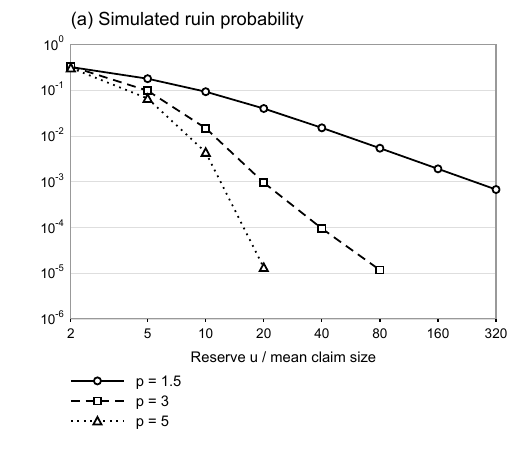}%
\includegraphics[width=.43\linewidth]{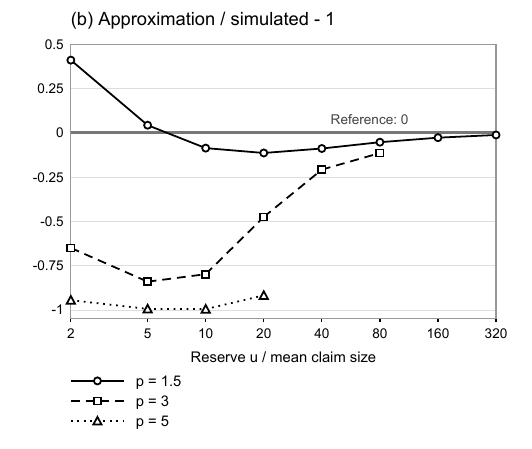}%
\captionof{figure}{Ruin probabilities for Pareto claims. (a) Simulated probability $\widehat\psi$. (b) Relative error $B/\widehat\psi-1$ of the integral approximation $B$. Circles, squares and triangles denote tail indices $p=1.5,3,5$, respectively. Both horizontal axes and the vertical axis in (a) are logarithmic. The thick line marks zero. We omit points with $u/\mu\ge160$ for $p=3$ and $u/\mu\ge40$ for $p=5$ because of insufficient precision. We plotted the numerical results using a reproducible script developed with the aid of generative AI.}\label{fig:num-heavy-tail}\end{center}
In the examples in Figure~\ref{fig:num-heavy-tail}, relative approximation errors tend to be smaller for heavier claim size tails. This observation is consistent with the interpretation that the approximation is more accurate when ruin is more often caused by one big jump.
\noindent\textbf{Comparison with fixed intensity.}\ 
Recall the function from Section~\ref{sec:heavy}, writing $g(\lambda):=g_{u,T}(\lambda)$ here:
\[g(\lambda)=\frac{1}{\theta\mu}\int_u^{u+\theta\mu\lambda T}\bar F(x)\,dx.\]
For the classical model with intensity fixed at $E[\Lambda]$, the approximation is $g(E[\Lambda])$. In the known-$\Lambda$ model, the intensity $\Lambda$ is random, but the insurer knows its value from the outset and sets the premium rate to $(1+\theta)\mu\Lambda$. Conditional on $\Lambda=\lambda$, this is the classical model with intensity $\lambda$ and premium rate $(1+\theta)\mu\lambda$. Tang's approximation to the conditional ruin probability is therefore $g(\lambda)$. Averaging over $\Lambda$ gives $E[g(\Lambda)]=B(u,T)$. This is also the approximation for our model, which we call the posterior mean model here because premiums are based on the posterior mean of $\Lambda$.

For $p=3$, the classical benchmark fixes $\lambda=E[\Lambda]=20$ and premium rate $(1+\theta)\mu\lambda=26$, with other conditions unchanged. We compare with Tang's \cite{tang2004asymptotics} integral approximation (see Theorem~3.1).

\begin{center}\small\setlength{\tabcolsep}{5pt}\begin{tabular}{r@{\hspace{10pt}}ccc@{\hspace{12pt}}cc}\toprule
$u/\mu$ & \multicolumn{3}{c}{Simulated ruin probability} & \multicolumn{2}{c}{Approximation} \\
 & Fixed $\lambda$ & Known random $\Lambda$ & Posterior mean & $g(E[\Lambda])$ & $E[g(\Lambda)]$ \\\midrule
20 & $8.61\times10^{-4}$ & $8.55\times10^{-4}$ & $9.48\times10^{-4}$ & $5.04\times10^{-4}$ & $4.98\times10^{-4}$ \\
40 & $9.05\times10^{-5}$ & $9.01\times10^{-5}$ & $9.42\times10^{-5}$ & $7.53\times10^{-5}$ & $7.47\times10^{-5}$ \\
80 & $1.16\times10^{-5}$ & $1.15\times10^{-5}$ & $1.17\times10^{-5}$ & $1.04\times10^{-5}$ & $1.03\times10^{-5}$ \\
\bottomrule\end{tabular}\captionof{table}{Ruin probabilities and approximations for the three models. Here $p=3,T=1,\Lambda\overset{P}{\sim}\Gamma(20,1)$, and $\lambda=20$ in the classical model. Each model uses 70 million paths; values are rounded to three significant figures.}\label{tab:num-heavy-probs}\end{center}

\begin{center}
\includegraphics[width=.45\linewidth]{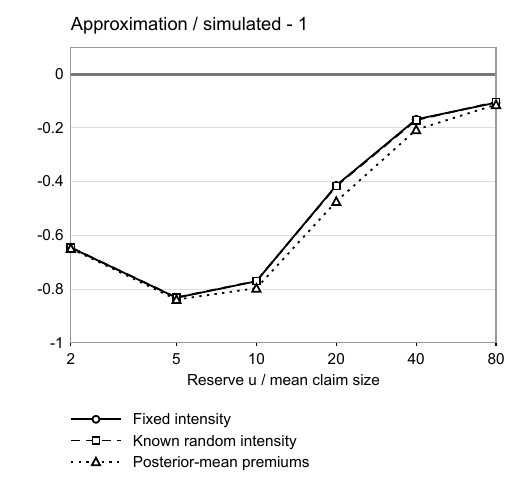}%
\captionof{figure}{Relative errors of the integral approximations at one year. Circles, squares and triangles indicate fixed intensity, known random intensity and posterior-mean premiums, respectively. The Pareto tail index is 3 and the Gamma intensity has variance 20. The horizontal axis is logarithmic. The thick line marks zero. We plotted the numerical results using a reproducible script developed with the aid of generative AI.}\label{fig:num-heavy-tang}\end{center}
The classical and known-$\Lambda$ models have nearly identical approximation accuracy, and their curves almost overlap in Figure~\ref{fig:num-heavy-tang}.
The concavity of $g$ and Jensen's inequality, established in Section~\ref{sec:heavy}, give $E[g(\Lambda)]\le g(E[\Lambda])$. In Table~\ref{tab:num-heavy-probs}, the simulated ruin probability is also lower in the known-$\Lambda$ model than in the classical model, agreeing with the ordering of the approximations.

The simulated ruin probability is higher in the posterior mean model than in the known-$\Lambda$ model. At $u/\mu=20$, among paths ruined before the horizon, the respective mean values of $\Lambda$ are 23.76 and 20.97, indicating a greater concentration of ruined paths at high intensities in the posterior mean model. A possible explanation is the discrepancy between the true $\Lambda$ and the posterior mean $E[\Lambda\mid\mathcal F_t^N]$ used to set premiums. At high intensities, the estimate can remain below the true value for some time, resulting in a shortfall in accumulated premiums. The two models share the same approximation, so its relative accuracy is poorer in the posterior mean model, which has the higher ruin probability.

The simulated ruin probability in the posterior mean model also exceeds that in the classical model. The increase from the known-$\Lambda$ model to the posterior mean model exceeds the decrease from the classical model to the known-$\Lambda$ model. This suggests that, in the present setting, the effects of estimation error and delayed premium adjustment outweigh the reduction associated with randomizing the intensity.

\subsection{Light-tailed claims}\label{sec:num-light}
We retain the common settings $\theta=0.3$, $\mu=1$, and the distribution of $\Lambda$ specified above, and assume that the claim sizes have the Gamma distribution $\Gamma(1,1)$. The adjustment equation and the definitions of $m$ and $a$ then give $\gamma=3/13$, $m=1.3$, and $a=0.39$. For moving horizons, we use the probability measure $Q$ introduced in Section~\ref{sec:gamma}. We estimate ruin probabilities under $P$ by weighted averages under $Q$, using the likelihood ratio at ruin and taking account of the actual overshoot. Across all numerical examples in this subsection, the maximum relative standard error (RSE) is about 0.020\%. The asymptotic approximation to the ultimate ruin probability takes the form
\[
 B_\infty(u):=\frac{\theta\mu}{a}e^{-\gamma u}=\frac{10}{13}e^{-3u/13}.
\]

For a finite horizon $t$, multiply this common factor by a coefficient approximating the conditional probability of ruin by time $t$ given eventual ruin. The approximations corresponding to Theorem~\ref{thm:gamma-main}(i),(ii) are

\[
\begin{aligned}
\text{(i)}\quad B_1(u,t)
 &:=B_\infty(u)\,Q\!\left(C>\frac{u}{a(t+\beta)^m}\right),\\[6pt]
\text{(ii)}\quad B_G(u,t)
 &:=B_\infty(u)\,E_Q\!\left[\Phi\!\left(\frac{aC(t+\beta)^m-u}{\sigma\sqrt u}\right)\right].
\end{aligned}
\]
We refer to $B_1$ as the first-order approximation and $B_G$ as the Gaussian approximation. The coefficient in (i) is the expectation under $Q$ of the indicator that $C$ exceeds the threshold $u/[a(t+\beta)^m]$. Incorporating Gaussian fluctuations, (ii) replaces this indicator by a smooth weight given by the normal distribution function $\Phi$, centered at the same threshold, and takes its expectation. The weight equals $1/2$ at the threshold, is smaller below it, and is larger above it. Both coefficients are adjustment factors between zero and one that account for the finite horizon in the ultimate ruin approximation.
Both approximations use $B_\infty(u)$ in place of $\psi_\infty(u)$. For $B_1$, we replace $1/(ad^m)$ in \eqref{eq:gamma-main-leading} by $u/[a(t+\beta)^m]$. For $B_G$, we use the Gaussian correction factor in \eqref{eq:gamma-main-gaussian}. Labels (i),(ii) denote $B_1,B_G$. Holding the intensity distribution fixed, set $t_u=d u^{1/m}$ ($d\approx0.2553$), giving a limiting $Q$ ruin fraction of 50\%. We compare $B_\infty,B_1,B_G$ with the same finite-horizon simulated probabilities.
For small $u$, the $\beta$ term makes the threshold $u/[a(t_u+\beta)^m]$ small relative to typical values of $C$, so the coefficient in (i) is close to one and $B_1$ nearly coincides with $B_\infty$.
\begin{center}
\includegraphics[width=.33333\linewidth]{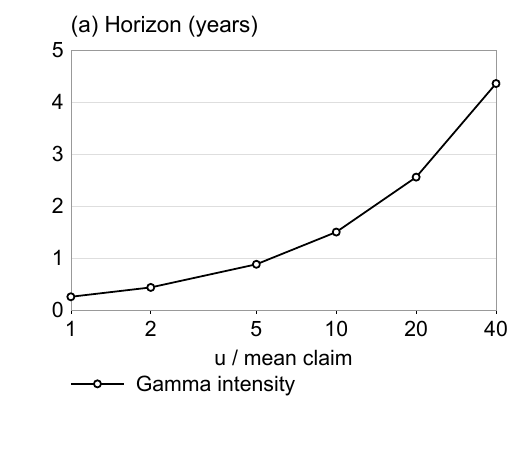}%
\includegraphics[width=.33333\linewidth]{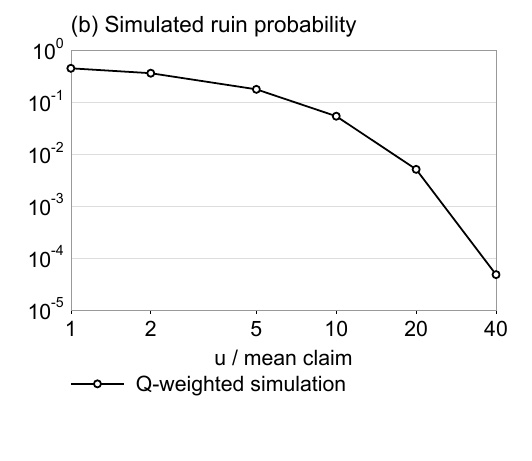}%
\includegraphics[width=.33333\linewidth]{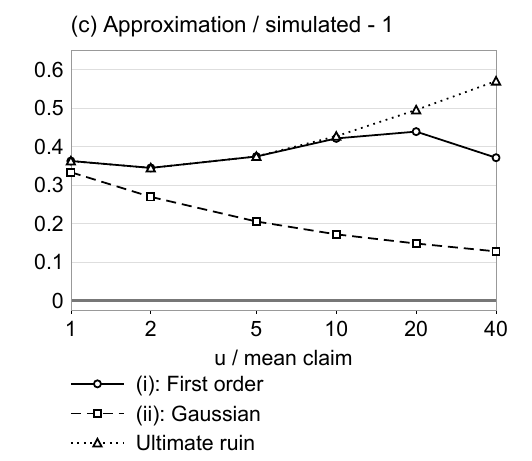}%
\captionof{figure}{Finite-time ruin for growing horizons. (a) Horizon in years. (b) Ruin probability estimated by weighted simulation under the tilted measure $Q$. (c) Relative errors of the first-order approximation (i, circles), Gaussian mixture approximation (ii, squares) and ultimate ruin approximation $B_\infty$ (triangles). All horizontal axes and the vertical axis in (b) are logarithmic. The thick line marks zero. We plotted the numerical results using a reproducible script developed with the aid of generative AI.}\label{fig:num-light-moving}\end{center}
Over the range shown in Figure~\ref{fig:num-light-moving}, (ii) has smaller errors than (i), and its error decreases as $u$ increases. The error of (i) is not monotone over this range. The ultimate ruin expression increasingly overestimates the finite-horizon probability beyond $u/\mu=2$. At $u/\mu=40$, the relative errors are about 57\%, 37\% and 13\% for $B_\infty$, (i) and (ii), respectively. With the limiting $Q$ ruin fraction fixed at 50\%, $B_\infty/\psi(u,t_u)-1$ tends to one, rather than zero.
\noindent\textbf{Errors at a fixed horizon.}\ The preceding horizons grow with $u$ as required by the theorem, whereas fixed-horizon accuracy is also practically relevant. Set $T=1$ year and $u/\mu\le40$, and compare with Segerdahl\textquotesingle s approximation for the classical model with fixed intensity $\lambda=20$ and premium rate 26 (see Asmussen and Albrecher \cite{asmussen2010ruin}, Chapter~V, Corollary~4.3). Unlike the heavy-tail case, relative asymptotic agreement is not guaranteed as $u\to\infty$ at fixed $T$.

For fixed horizons, we aim to generate sufficiently many paths leading to ruin within the horizon even at large initial reserves. In both models, we therefore use exponential tilting with a parameter $r$ greater than the adjustment coefficient $\gamma$ when necessary to induce earlier ruin. Specifically, we choose the smallest $r\geq\gamma$ such that the expected value of $R_T$ under the tilted measure is at least $u$. As for moving horizons, we estimate ruin probabilities using the likelihood ratio at ruin.

For an approximation $B$, use the natural log ratio $\ell:=\log(B/\widehat\psi)$.
$\ell>0$ indicates overestimation and $\ell<0$ indicates underestimation. We regard the approximation as more accurate when $|\ell|$ is smaller.
\begin{center}
\includegraphics[width=.60\linewidth]{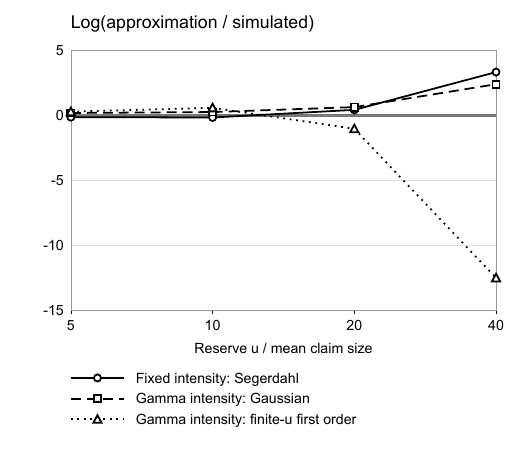}%
\captionof{figure}{Log ratios of approximations to simulated ruin probabilities at a one-year horizon. Circles indicate Segerdahl's approximation for fixed intensity. Squares and triangles indicate the Gaussian mixture approximation (ii) and the first-order approximation (i), respectively, for Gamma intensity. The horizontal axis is logarithmic and the vertical axis is linear. The thick line marks zero. We plotted the numerical results using a reproducible script developed with the aid of generative AI.}\label{fig:num-light-fixed}\end{center}
\begin{center}\small\setlength{\tabcolsep}{3pt}\begin{tabular}{r@{\hspace{12pt}}cc@{\hspace{18pt}}cc}\toprule
 & \multicolumn{2}{c}{\shortstack{Gamma intensity\\Gaussian (ii)}} & \multicolumn{2}{c}{\shortstack{Fixed $\lambda$\\Segerdahl}}\\\cmidrule(lr){2-3}\cmidrule(lr){4-5}
$u/\mu$ & \makebox[16mm][c]{Ruin prob.} & \makebox[16mm][c]{$\ell$} & \makebox[16mm][c]{Ruin prob.} & \makebox[16mm][c]{$\ell$}\\\midrule
10 & \makebox[16mm][c]{$4.1\times10^{-2}$} & \makebox[16mm][c]{0.24} & \makebox[16mm][c]{$3.8\times10^{-2}$} & \makebox[16mm][c]{-0.18}\\
20 & \makebox[16mm][c]{$1.5\times10^{-3}$} & \makebox[16mm][c]{0.62} & \makebox[16mm][c]{$1.1\times10^{-3}$} & \makebox[16mm][c]{0.41}\\
40 & \makebox[16mm][c]{$6.8\times10^{-7}$} & \makebox[16mm][c]{2.38} & \makebox[16mm][c]{$1.8\times10^{-7}$} & \makebox[16mm][c]{3.31}\\
\bottomrule\end{tabular}\captionof{table}{Comparison at the same reserve and horizon. Probabilities are model-specific simulation results; each block computes $\ell$ using its own approximation and simulation result.}\label{tab:num-light-fixed}\end{center}
As shown in Figure~\ref{fig:num-light-fixed}, log-ratio accuracy deteriorates as $u$ increases. A possible explanation is that, in each model, the fixed horizon $T$ falls increasingly far below the typical ruin time under the measure obtained by exponential tilting with the adjustment coefficient $\gamma$. The approximation is therefore evaluated farther into the left tail of the ruin time distribution. As shown in Table~\ref{tab:num-light-fixed}, at $u/\mu=40$, simulated probabilities are $6.8\times10^{-7}$ for Gamma intensity and $1.8\times10^{-7}$ for fixed intensity, and both approximations substantially overestimate them. At fixed horizons, the present Gaussian and classical Segerdahl approximations give log ratios of a similar order of magnitude. The first-order approximation instead substantially underestimates the probability at $u/\mu=40$.
\par\endgroup
\clearpage

\section{Discussion and Conclusion}\label{sec:discussion}

\subsection{Extensions with deterministic time dependence}\label{sec:time-extension}
A known deterministic factor can be incorporated into both the claim intensity and the premium rate by an exact time change. As in Section~\ref{sec:model}, the claim sizes $(X_k)_{k\ge1}$ in each model are independent positive random variables with common distribution function $F$ and finite mean $\mu$. Retain the safety loading $\theta>0$ and write $c_0:=(1+\theta)\mu$.

In this section, let $\lambda(t)$ be a deterministic, measurable, locally integrable function of time that is positive almost everywhere. Define its cumulative integral by $A_\lambda(t):=\int_0^t\lambda(v)\,dv$. We assume that $A_\lambda(t)\to\infty$ as $t\to\infty$.

First, consider a model whose claim count process $N^{\mathrm{det}}=(N_t^{\mathrm{det}})_{t\ge0}$ is a nonhomogeneous Poisson process with intensity $\lambda(t)$ at time $t$. The premium rate at time $t$ is $c_0\lambda(t)$, and the sequence of claim sizes is independent of $N^{\mathrm{det}}$. Denote its finite-time ruin probability by $\psi_{\mathrm{det}}(u,t)$, and that of the classical unit-intensity model with premium rate $c_0$ by $\psi_{\mathrm{cl}}(u,t;1)$.
\begin{proposition}\label{prop:ext-det}

For $t\ge0$,
\begin{equation}\label{eq:ext-det-identity}
 \psi_{\mathrm{det}}(u,t)=\psi_{\mathrm{cl}}(u,A_\lambda(t);1).
\end{equation}
\end{proposition}
\begin{proof}
Since $A_\lambda$ is continuous, strictly increasing and unbounded, its inverse is defined on $[0,\infty)$. The time-changed process $N_s^0:=N^{\mathrm{det}}_{A_\lambda^{-1}(s)}$ is a unit-rate Poisson process and remains independent of the sequence of claim sizes. The cumulative premium by time $t$ is $c_0A_\lambda(t)$, so ruin by time $t$ corresponds under this time change to ruin by time $A_\lambda(t)$ in the classical model. This proves \eqref{eq:ext-det-identity}.
\end{proof}

Since $A_\lambda(t)\to\infty$ as $t\to\infty$, the ultimate ruin probability also coincides with that of the classical unit-intensity model. Under the respective assumptions, the classical Segerdahl approximation (see Asmussen and Albrecher \cite{asmussen2010ruin}, Chapter~V, Corollary~4.3) and Tang's \cite{tang2004asymptotics} uniform asymptotic formula (see Theorem~3.1) apply with the horizon replaced by $A_\lambda(t)$. The horizon condition in Segerdahl's result is imposed on the transformed time, and the uniformity over horizons in Tang's result is preserved by this substitution.

Next, we incorporate uncertainty in the intensity in addition to its deterministic time dependence, extending the model to one with intensity $\Lambda\lambda(t)$. In this model, the premium rate is set using the posterior mean of $\Lambda$ given the observed history.

Let $\Lambda$ have the same distribution $G$ as in Section~\ref{sec:model}, with $P(\Lambda>0)=1$ and $E[\Lambda]<\infty$. Conditional on $\Lambda=\ell$, let $N^{(\lambda)}$ be a nonhomogeneous Poisson process with intensity $\ell\lambda(t)$ at time $t$, with the sequence of claim sizes independent of $(\Lambda,N^{(\lambda)})$. Define the observation filtration by
\[
 \mathcal F_t^{(\lambda)}:=\sigma\!\left(
 N_s^{(\lambda)},\ X_k\mathbf1_{\{k\le N_s^{(\lambda)}\}}:
 0\le s\le t,\ k\ge1\right),\qquad t\ge0.
\]
This sigma-field is generated by the count history up to time $t$ and the sizes of the claims that have occurred by that time. Define the premium rate by $c_\lambda(t):=c_0\lambda(t)E[\Lambda\mid\mathcal F_t^{(\lambda)}]$ and denote the corresponding finite-time ruin probability by $\psi_\lambda(u,t)$.
\begin{proposition}\label{prop:ext-product}

For every $t\ge0$, with $\psi$ as in \eqref{eq:ruin},

\begin{equation*}
 \psi_\lambda(u,t)=\psi(u,A_\lambda(t)).
\end{equation*}
\end{proposition}
\begin{proof}
Put $\widehat N_s^{(\lambda)}:=N^{(\lambda)}_{A_\lambda^{-1}(s)}$ and $\widehat{\mathcal F}_s^{(\lambda)}:=\mathcal F^{(\lambda)}_{A_\lambda^{-1}(s)}$. Conditional on $\Lambda=\ell$, the transformed count process is Poisson with rate $\ell$, and the sequence of claim sizes remains independent of $(\Lambda,\widehat N^{(\lambda)})$. Applying $A_\lambda^{-1}$ to the transformed arrival times recovers the original arrival times, with the claim sizes unchanged. Thus $\widehat{\mathcal F}^{(\lambda)}$ is exactly the marked observation history of the transformed process. Substitution of $r=A_\lambda(v)$ in the cumulative premium gives
\[
 \int_0^{A_\lambda^{-1}(s)}c_\lambda(v)\,dv
 =c_0\int_0^s E[\Lambda\mid\widehat{\mathcal F}_r^{(\lambda)}]\,dr.
\]
The transformed claims and premium rule therefore coincide with those of Section~\ref{sec:model}. Since the time change is continuous and strictly increasing, ruin by time $t$ corresponds to ruin by time $A_\lambda(t)$ in that model, proving the identity.
\end{proof}

For a Gamma prior, the posterior mean is $E[\Lambda\mid\mathcal F_t^{(\lambda)}]=(\alpha+N_t^{(\lambda)})/(\beta+A_\lambda(t))$.

Proposition~\ref{prop:ext-product} transfers Theorems~\ref{claim:heavy} and~\ref{thm:gamma-main}: for heavy tails the relative asymptotic remains uniform over $t\ge t_0$ for every fixed $t_0>0$, since $A_\lambda(t)\ge A_\lambda(t_0)>0$; for the Gamma light-tail case the horizon condition becomes
\[
 \frac{A_\lambda(t_u)}{u^{\frac{1}{m}}}\to d\in(0,\infty),\qquad u\to\infty,
\]
and $t_u+\beta$ in the Gaussian mixture expression is replaced by $A_\lambda(t_u)+\beta$. Each application retains the assumptions of the corresponding result.

\subsection{Discussion of the results and future work}\label{sec:concluding-discussion}
The mixed Poisson model studied in this paper is transformed into the classical model with unit claim intensity by the time change based on its random compensator. Under this transformation, quantities such as the ultimate ruin probability and the distribution of the overshoot conditional on ruin coincide with those in the classical model. However, this time change makes the time horizon random, so finite-time ruin probabilities generally differ between the two models at the same fixed horizon.

The heavy-tail result gives a relative asymptotic formula that holds uniformly over finite horizons $t\ge t_0$, for any fixed $t_0>0$. In practice, $t_0$ can be chosen to match the time unit used for observation. This unit can be arbitrarily short; once fixed at a positive value, the relative asymptotic formula holds uniformly over all finite horizons $t\ge t_0$.

The approximation obtained in Section~\ref{sec:heavy} is the average, over the distribution of $\Lambda$, of the fixed-intensity classical approximation $g_{u,t}(\lambda)=\lambda\int_0^t\bar F(u+\theta\mu\lambda s)\,ds$. This leading term corresponds to ruin caused by a single large claim exceeding the reserve plus accumulated mean net income, while fluctuations in premiums based on the posterior mean are asymptotically negligible relative to the leading term. As net income accumulates over time, a larger claim is needed to cause ruin, so the increment in the approximation from extending the horizon decreases. Since the fixed-intensity approximation depends on intensity and horizon through their product, the same property holds as intensity increases. By this concavity, the approximation with mixed intensity is no greater than that for the classical model with intensity fixed at its mean. For fixed horizons, the asymptotic formula also has the same claim-tail order as in the classical model.

At finite initial reserves, the approximation may be more accurate when ruin is more often caused by one big jump. The tendency for relative approximation errors to be smaller for heavier claim size tails in Section~\ref{sec:num-heavy} is consistent with this interpretation. Moreover, the lower ruin probabilities in the known-$\Lambda$ model than in the classical model at the mean intensity suggest that increases in intensity may produce diminishing increments in ruin risk, and that intensity heterogeneity may affect ruin probabilities in ways not captured by replacing intensity with its mean.

We next consider the light-tail result for a Gamma prior. It concerns horizons of order $u^{1/m}$ and identifies the leading exponentially rescaled probability through the distribution of $C$. The difference in time scales can be seen from the drift under the respective tilted measures. The accumulated drift is $at$ in the classical model with unit claim intensity and $aA_t$ in our model. The rate at which $A_t$ accumulates increases with each claim and decreases between claims. Under $P$, these two effects balance on average. Under $Q$, the claim intensity is multiplied by $m>1$, and the resulting imbalance causes the expected rate of accumulation to grow in proportion to $(t+\beta)^{m-1}$. This helps explain the exponent $m$ in the asymptotic relation $aA_t\sim aC(t+\beta)^m$, which holds $Q$-almost surely as $t\to\infty$ by Proposition~\ref{prop:clock}. Equating the accumulated drift to $u$ gives the deterministic reference time $u/a$ in the classical model and the random reference time $(u/(aC))^{1/m}-\beta$ in our model. Since $m>1$, the latter grows more slowly with $u$, on the scale $u^{1/m}$ rather than $u$. In the Gaussian mixture formula of Theorem~\ref{thm:gamma-main}\textup{(ii)}, expanding the argument of the normal distribution function around this random reference time gives a calendar-time fluctuation scale of $u^{1/m-1/2}$, with a coefficient that also depends on $C$. In our model, the asymptotics of the ruin time under the transformed measure can be connected to the finite-time ruin probabilities under the original measure $P$ through the change-of-measure identity and overshoot separation.

In the numerical examples in Section~\ref{sec:num-light}, where the horizons increase with the initial reserve as specified in the theorem, the Gaussian approximation has smaller errors than the first-order approximation. However, the two approximations have the same leading limit, and Theorem~\ref{thm:gamma-main} alone does not determine their relative accuracy.

In the fixed-horizon examples, approximation accuracy deteriorates as the initial reserve increases, both for our Gaussian mixture approximation in the Gamma prior model and for Segerdahl's normal approximation in the classical model. The asymptotic formulas apply to horizons that grow with the initial reserve. When the horizon is held fixed, however, it falls increasingly far below the typical ruin time under the respective transformed measure as $u$ increases. The approximation is therefore evaluated farther into the left tail of the ruin time distribution, which may contribute to the loss of accuracy.

Section~\ref{sec:time-extension} shows that a known deterministic time factor, applied to both the intensity and the premium rate, can be handled by an exact time change. This transfers classical results to the deterministic-intensity model and the results of Sections~\ref{sec:heavy}--\ref{sec:gamma} to the product-intensity model.

Future work includes a theoretical comparison of the approximation errors in parts \textup{(i)} and \textup{(ii)} of Theorem~\ref{thm:gamma-main}. In both formulas the remainder inside the braces is $o(1)$, so the error in the ruin probability is $o(e^{-\gamma u})$. Comparing their accuracy requires a more detailed analysis of the decay rates or leading terms of these errors. Extending the light-tail finite-time ruin asymptotics beyond the Gamma prior is also important. Even when no analytic expression for the posterior mean is available, the growth of the compensator under the transformed measure needs to be studied to identify the scale on which the central ruin time grows with $u$. A further direction is to consider models with stochastically varying intensity that cannot be expressed as the product of a time-constant random variable and a deterministic function of time. A corresponding premium rule would use the conditional mean of the current intensity given the observed claim history. In that setting, a deterministic time change generally cannot remove the temporal variation, and both the evolving posterior and the random transformed horizon must be analyzed.

\clearpage
\begin{samepage}
\section*{CRediT authorship contribution statement}
\noindent\textbf{Masashi Tomita:} Writing -- original draft, Methodology, Formal analysis, Software.\par
\noindent\textbf{Yasutaka Shimizu:} Writing -- review \& editing, Methodology, Formal analysis, Supervision, Funding acquisition.

\section*{Data availability}
The data used in the numerical experiments were generated by Monte Carlo simulation. No external datasets were used.

\section*{Declaration of competing interest}
Masashi Tomita is employed by Meiji Yasuda Life Insurance Company, which had no involvement in this research. The authors declare no other competing interests.

\section*{Acknowledgements}
The second author is partially supported by the Japan Society for the Promotion of Science (JSPS) KAKENHI, Grant-in-Aid for Scientific Research (B) (Grant No.~24K02907), Grant-in-Aid for Scientific Research (C) (Grant No.~24K06875), and the Japan Science and Technology Agency (JST) CREST (Grant No.~JPMJCR2115).
\end{samepage}

\clearpage
\appendix
\makeatletter
\let\originalseccntformat\@seccntformat
\renewcommand*{\@seccntformat}[1]{%
  \expandafter\ifx\csname c@#1\endcsname\c@section
    \appendixname~\thesection.\enspace
  \else
    \originalseccntformat{#1}%
  \fi}
\makeatother

\section{Proof of Theorem~\ref*{claim:heavy}}\label{sec:proof-heavy}\label{app:heavy}
Throughout this appendix, the assumptions of Theorem~\ref{claim:heavy} hold. All expectations are under $P$. In particular, $P(\Lambda>0)=1$ makes every claim epoch finite almost surely, and the exponential-increment result cited in Section~\ref{sec:model-tools} shows that the increment sequence $(I_i)_{i\ge1}$ consists of independent and identically distributed random variables with an exponential distribution of mean one. This sequence is also independent of the sequence of claim sizes.

Following Tang's \cite{tang2004asymptotics} decomposition, we estimate uncertainty in claim sizes and fluctuations of accumulated premium between claims separately. This allows us to use the exponential distribution of accumulated premium between claims under $P$ while expressing the ruin asymptotics as an integral with respect to $G$. Since the increments in the leading terms do not involve the increment sequence $(I_i)_{i\ge1}$, we estimate these terms conditional on $\Lambda=\lambda$ and integrate the uniform relative error bounds against $G$. In contrast, for fluctuations of accumulated premium between claims, conditioning on $\Lambda=\lambda$ does not in general preserve the exponential distributions of the variables in the increment sequence $(I_i)_{i\ge1}$. We therefore estimate these fluctuations without conditioning and show that their contribution is exponentially small and asymptotically negligible relative to the leading terms.

We next decompose the ruin event by separating fluctuations in claim sizes from those in accumulated premiums. Since the surplus can decrease only at claim times, expressing the accumulated net loss at these times gives
\begin{equation*}
 \psi(u,t)=P\left(\max_{1\le k\le N_t}
 \sum_{i=1}^k\{X_i-(1+\theta)\mu I_i\}>u\right).
\end{equation*}
The event is empty when $N_t=0$.

Following Tang's \cite{tang2004asymptotics} decomposition (see Section~4), fix $0<\varepsilon<\theta$ and $0<\delta<1$. Write $c_0=(1+\theta)\mu$ and $d:=\theta\mu$, and define $b_\pm:=c_0\pm\varepsilon\mu$ and $d_\pm:=b_\pm-\mu=(\theta\pm\varepsilon)\mu$. Also set $x_\pm:=(1\pm\delta)u$. The signs are taken consistently.
Define the four probabilities
\begin{equation}\label{eq:heavy-p13}
 P_1(u,t):=P\left(\max_{1\le k\le N_t}\sum_{i=1}^k(X_i-b_-)>x_-\right),
\end{equation}
\begin{equation}\label{eq:heavy-p13-2}
 P_3(u,t):=P\left(\max_{1\le k\le N_t}\sum_{i=1}^k(X_i-b_+)>x_+\right),
\end{equation}
\begin{equation}\label{eq:heavy-p24}
 P_2(u):=P\left(\sup_{k\ge0}\sum_{i=1}^k(b_--c_0I_i)\ge\delta u\right),
\end{equation}
\begin{equation}\label{eq:heavy-p24-2}
 P_4(u):=P\left(\sup_{k\ge0}\sum_{i=1}^k(c_0I_i-b_+)\ge\delta u\right).
\end{equation}
The sum for $k=0$ is zero, and an empty maximum in \eqref{eq:heavy-p13}--\eqref{eq:heavy-p13-2} is zero.
The terms $P_1,P_3$ assess uncertainty in claim sizes, whereas $P_2,P_4$ assess uncertainty arising from fluctuations in accumulated premium between claims.

Splitting each increment as $X_i-c_0I_i=(X_i-b_\pm)+(b_\pm-c_0I_i)$ gives the pathwise bounds
\begin{equation}
\psi(u,t)\le P_1(u,t)+P_2(u),\label{eq:heavy-upper}
\end{equation}
\begin{equation}
\psi(u,t)\ge P_3(u,t)-P_4(u).\label{eq:heavy-lower}
\end{equation}

We first estimate $P_1,P_3$ by conditioning and mixing. The following lemma is based on Tang \cite{tang2004uniform} (see Theorem~4.1 and Corollary~5.2).
\begin{lemma}[{Tang \cite{tang2004asymptotics}, Lemma~4.2}]\label{lem:heavy-mixing}
Let $(V_i)_{i\ge1}$ be independent and identically distributed random variables with common distribution function $F_V$ and finite mean $E[V_1]=-d_V<0$. Assume that the right tail $\bar F_V$ is consistently varying. Let $(N_t^{\mathrm r})_{t\ge0}$ be a renewal counting process independent of this sequence. Then, as $x\to\infty$,
\[
 P\left(\max_{1\le k\le N_t^{\mathrm r}}\sum_{i=1}^k V_i>x\right)
 \sim \frac{1}{d_V}\int_x^{x+d_V\ell(t)}\bar F_V(y)\,dy,
\]
uniformly over finite $t$ with $\ell(t)>0$, where $\ell(t):=E[N_t^{\mathrm r}]$. An empty maximum is taken to be zero.
\end{lemma}

For fixed $\varepsilon,\delta$ as above, the right tails of $X_i-b_\pm$ are consistently varying because fixed shifts preserve consistent variation. As in Tang \cite{tang2004asymptotics}, apply Lemma~\ref{lem:heavy-mixing} to the increments $X_i-b_\pm$ and the conditional Poisson process given $\Lambda=\lambda>0$. Since the intensity $\lambda$ enters only through the time argument $\lambda t$ of a rate-one Poisson process, the relative error is bounded uniformly over $\lambda,t>0$. Integrating this bound against $G$ gives
\begin{equation}\label{eq:heavy-mixing}
 \sup_{t>0}\left|\frac{P_1(u,t)}{H_-(u,t)}-1\right|\to0,\qquad \sup_{t>0}\left|\frac{P_3(u,t)}{H_+(u,t)}-1\right|\to0,
 \qquad u\to\infty.
\end{equation}
Here,
\begin{equation*}
 H_+(u,t):=\int_{(0,\infty)}\int_0^{\lambda t}\bar F(x_++b_++d_+s)\,ds\,dG(\lambda),
\end{equation*}
and $H_-$ is defined by replacing $x_+,b_+,d_+$ with $x_-,b_-,d_-$, respectively. These integrals are positive and satisfy $H_\pm(u,t)\le d_\pm^{-1}\int_{x_\pm+b_\pm}^{\infty}\bar F(y)\,dy<\infty$.

We next estimate the terms arising from accumulated-premium fluctuations.
\begin{lemma}\label{lem:heavy-errors}
For fixed $\varepsilon,\delta$, there exist $r_-,r_+>0$ such that
\begin{equation}\label{eq:heavy-exponential}
 P_2(u)\le e^{-r_-\delta u},\qquad P_4(u)\le e^{-r_+\delta u}
\end{equation}
for all $u>0$. For every fixed $t_0>0$,
\begin{equation}\label{eq:heavy-relative}
 \sup_{t\ge t_0}\frac{P_2(u)+P_4(u)}{B(u,t)}\to0,\qquad u\to\infty.
\end{equation}
\end{lemma}
\begin{proof}
Work under $P$ without conditioning on $\Lambda$. Put $V_i^-:=b_--c_0I_i$ and $V_i^+:=c_0I_i-b_+$. Each sequence consists of independent and identically distributed random variables with mean $-\varepsilon\mu$. Direct calculation gives
\[
\begin{aligned}
 E[e^{rV_1^-}]&=\frac{e^{rb_-}}{1+rc_0},\quad r\ge0,\\
 E[e^{rV_1^+}]&=\frac{e^{-rb_+}}{1-rc_0},\quad 0\le r<c_0^{-1}.
\end{aligned}
\]
Both expressions equal one at zero and have derivative $-\varepsilon\mu$ there. Choose $r_-,r_+>0$ small enough that $E[e^{r_\pm V_1^\pm}]\le1$. For $k\ge0$, put $Z_k^\pm:=\exp\{r_\pm\sum_{i=1}^kV_i^\pm\}$. Each process is a nonnegative supermartingale with initial value one relative to the filtration generated by the $I_i$. The maximal inequality on $0\le k\le n$, followed by $n\to\infty$, proves \eqref{eq:heavy-exponential}. The negative drift also gives $\sum_{i=1}^kV_i^\pm\to-\infty\ (k\to\infty)$ almost surely, so a positive supremum is attained and the events with $\ge$ in \eqref{eq:heavy-p24}--\eqref{eq:heavy-p24-2} are indeed covered by these hitting bounds.

To compare these bounds with $B(u,t)$, recall that $F$ is long-tailed. Thus $\bar F(x+c)/\bar F(x)\to1$ as $x\to\infty$ for every fixed real $c$ (see Tang \cite{tang2004asymptotics}, Section~2). Hence, for any $r>0$, $\bar F(n+1)/\bar F(n)\ge e^{-r/2}$ for all sufficiently large integers $n$. Iteration and monotonicity then give
\begin{equation}\label{eq:heavy-exp-tail}
 e^{-ru}=o(\bar F(u))\qquad(r>0).
\end{equation}

Write the main term as
\begin{equation*}
 B(u,t)=\int_{(0,\infty)}\int_0^{\lambda t}\bar F(u+ds)\,ds\,dG(\lambda).
\end{equation*}
For fixed $t_0>0$, the long-tailedness of $F$ and dominated convergence give, as $u\to\infty$,
\begin{equation}\label{eq:heavy-fixed}
 \frac{B(u,t_0)}{\bar F(u)}
 =\int_{(0,\infty)}\int_0^{\lambda t_0}
   \frac{\bar F(u+ds)}{\bar F(u)}\,ds\,dG(\lambda)
 \to t_0E[\Lambda]>0.
\end{equation}
The ratio inside the integral is at most one, and the integration domain has finite measure $t_0E[\Lambda]$. Since $B(u,t)\ge B(u,t_0)$ for $t\ge t_0$, equations \eqref{eq:heavy-exp-tail}, \eqref{eq:heavy-exponential} and \eqref{eq:heavy-fixed} imply \eqref{eq:heavy-relative}.
\end{proof}

Finally, we compare $H_-,H_+$ uniformly with the leading term $B$.
\begin{lemma}\label{lem:heavy-comparison}
For every $\eta\in(0,1)$, one can fix sufficiently small $\varepsilon,\delta>0$ such that, for all sufficiently large $u$ and all $t>0$,
\begin{equation}\label{eq:heavy-comparison}
 H_-(u,t)\le(1+\eta)B(u,t),\qquad H_+(u,t)\ge(1-\eta)B(u,t).
\end{equation}
\end{lemma}
\begin{proof}
By consistent variation in \eqref{eq:cv}, for every $\eta\in(0,1)$ there exist $h\in(0,1)$ and $u_\eta$ such that, for every $x\ge u_\eta$,
\begin{equation}\label{eq:heavy-tail-ratios}
 \bar F((1-h)x)\le(1+\eta)\bar F(x),\qquad \bar F((1+h)x)\ge(1-\eta)\bar F(x).
\end{equation}
Following Tang \cite{tang2004asymptotics}, we compare the arguments of $\bar F$ in $H_\pm$ and $B$. By definition,
\[
 \sup_{s\ge0}\left|\frac{x_\pm+b_\pm+d_\pm s}{u+ds}-1\right|
 \le\delta+\frac{\varepsilon}{\theta}+\frac{b_+}{u}.
\]
Choose $h,u_\eta$ as in \eqref{eq:heavy-tail-ratios}. Fixing sufficiently small $\varepsilon,\delta>0$ and taking $u\ge u_\eta$ sufficiently large makes the right-hand side at most $h$. Monotonicity and \eqref{eq:heavy-tail-ratios} then give $\bar F(x_-+b_-+d_-s)\le(1+\eta)\bar F(u+ds)$ and $\bar F(x_++b_++d_+s)\ge(1-\eta)\bar F(u+ds)$ for every $s\ge0$. Integrating over $s\in[0,\lambda t]$ and then against $G$ proves \eqref{eq:heavy-comparison} for every $t>0$.
\end{proof}

Combining these estimates completes the proof of the theorem.
\begin{proof}[Proof of Theorem~\ref{claim:heavy}]
Fix $t_0>0$ and $\eta\in(0,1/4)$. Choose and fix $\varepsilon,\delta$ using Lemma~\ref{lem:heavy-comparison}. For all sufficiently large $u$, \eqref{eq:heavy-mixing} gives
\[
\begin{gathered}
 P_1(u,t)\le(1+\eta)H_-(u,t),\\
 P_3(u,t)\ge(1-\eta)H_+(u,t)
\end{gathered}
\]
for all $t>0$. At the same time Lemma~\ref{lem:heavy-errors} ensures
\[
 \sup_{t\ge t_0}\frac{P_2(u)+P_4(u)}{B(u,t)}\le\eta.
\]
Combining these bounds with \eqref{eq:heavy-upper}--\eqref{eq:heavy-lower} and \eqref{eq:heavy-comparison} yields
\[
 (1-\eta)^2-\eta\le\frac{\psi(u,t)}{B(u,t)}\le(1+\eta)^2+\eta
 \qquad(t\ge t_0).
\]
Hence
\[
 \limsup_{u\to\infty}\sup_{t\ge t_0}
 \left|\frac{\psi(u,t)}{B(u,t)}-1\right|\le3\eta+\eta^2.
\]
Letting $\eta\downarrow0$ proves the theorem. The order is to fix $\eta$, then fix $\varepsilon,\delta$ accordingly, then let $u\to\infty$, and finally let $\eta\downarrow0$.
\end{proof}

\section{Proofs related to the change of measure}\label{sec:tilt-basic}

\begin{proof}[Proof of Proposition~\ref{prop:tilt}]
Let $\nu^P$ be the predictable compensator of the marked claim measure $\mathcal N$ under $P$ with respect to the observation filtration $(\mathcal F_t)_{t\ge0}$.
Since the claim sizes are independent marks with distribution $F$ and the counting process $N$ has compensator $A$ under $P$, we have $\nu^P(dt,dy)=F(dy)\,dA_t$.

Since $X_1>0$ and $\gamma>0$, $m=M_X(\gamma)>1$.

For a process $Y$ with left limits, write $Y_{t-}:=\lim_{s\uparrow t}Y_s$ and $\Delta Y_t:=Y_t-Y_{t-}$ for its left limit and jump at $t>0$, respectively.

Define the process $M$ by
\[
 M_t:=\int_0^t\int_0^\infty(e^{\gamma y}-1)(\mathcal N-\nu^P)(ds,dy).
\]
The process $M$ is a local $P$-martingale. Write $\mathcal E(M)$ for the Dol\'eans--Dade stochastic exponential of $M$. Since $M$ has no continuous local martingale part and $1+\Delta M_s=e^{\gamma\Delta S_s}$ at each claim time, the product formula for the stochastic exponential gives
\[
 \mathcal E(M)_t=\exp\{\gamma S_t-(m-1)A_t\}=e^{\gamma R_t}=Z_t.
\]
Here we used the adjustment equation $m-1=\gamma(1+\theta)\mu$. Therefore,
\[
 dZ_t=Z_{t-}\,dM_t.
\]
The initial value is $Z_0=1$, and $Z$ is a nonnegative local $P$-martingale.

Put $r_t:=\beta/(\beta+t)$. Integrating the posterior mean in \eqref{eq:posterior} over time gives, for every finite $t$, the pathwise identity

\begin{equation*}
 A_t=\alpha\log\frac{\beta+t}{\beta}
       +\sum_{j=1}^{N_t}\log\frac{\beta+t}{\beta+T_j}.
\end{equation*}

Conditional on the count history and $\Lambda$, integrating out the independent claim sizes gives $E[e^{\gamma S_t}\mid\mathcal F_t^N,\Lambda]=m^{N_t}$. For $0\le s\le t$, put $h_t(s):=m\{(\beta+s)/(\beta+t)\}^{m-1}$. The conditional Poisson product formula then yields

\begin{equation*}
\begin{aligned}
 E[Z_t\mid\Lambda=\lambda]
 &=r_t^{\alpha(m-1)}E\left[\prod_{j=1}^{N_t}h_t(T_j)\mid\Lambda=\lambda\right]\\
 &=r_t^{\alpha(m-1)}\exp\{\lambda\beta(1-r_t^{m-1})\}.
\end{aligned}
\end{equation*}

Here we used $\int_0^t(h_t(s)-1)\,ds=\beta(1-r_t^{m-1})$. This value is less than $\beta$ for finite $t$, so the Gamma moment generating function gives $E[Z_t]=r_t^{\alpha(m-1)}r_t^{-\alpha(m-1)}=1$. Thus the nonnegative local martingale $Z$ is a true $P$-martingale.
\end{proof}

\begin{proof}[Proof of Proposition~\ref{prop:martingales}]
Fix a finite deterministic time $T$. By Proposition~\ref{prop:tilt}, $Z=\mathcal E(M)$ is a strictly positive true $P$-martingale with $Z_0=1$. Thus the restrictions of $P$ and $Q$ to $\mathcal F_T$ are equivalent, with density process $(Z_t)_{0\le t\le T}$. Moreover, $\nu^P(dt,dy)=F(dy)\,dA_t$ is absolutely continuous in time. Applying Eberlein and Kallsen \cite{eberlein2019mathematical} (see Proposition~3.73), with zero continuous martingale term and integrand $e^{\gamma y}-1$ in the compensated random measure integral, gives
\[
 \nu^Q(dt,dy)=e^{\gamma y}\nu^P(dt,dy)=mF_\gamma(dy)\,dA_t
\]
on $[0,T]$. Since $T$ is arbitrary, this proves \eqref{eq:compensators} on every finite time interval.
\end{proof}

\noindent\textit{Martingale decomposition.}\label{app:martingale-calculations}\ The processes $\widetilde N$ and $L$ can be expressed as integrals against the compensated marked measure as follows:
\[
\begin{aligned}
 \int_0^t\int_0^\infty(\mathcal N-\nu^Q)(ds,dy)
 &=N_t-mA_t=\widetilde N_t,\\
 \int_0^t\int_0^\infty y(\mathcal N-\nu^Q)(ds,dy)
 &=S_t-m\mu_1^Q A_t=R_t-aA_t=L_t.
\end{aligned}
\]
Thus $\widetilde N$ and $L$ are local $Q$-martingales on every finite time interval. Here $a=m\mu_1^Q-(1+\theta)\mu>0$ by strict convexity of $M_X$ and the adjustment equation.\label{app:coefficient-positivity}

The predictable quadratic variations and covariation are computed as follows.
\begin{equation*}
 \langle\widetilde N\rangle_t=\int_0^t\int_0^\infty\nu^Q(ds,dy)=mA_t.
\end{equation*}
\begin{equation*}
 \langle L,\widetilde N\rangle_t=\int_0^t\int_0^\infty y\nu^Q(ds,dy)=m\mu_1^Q A_t.
\end{equation*}
\begin{equation*}
 \langle L\rangle_t=\int_0^t\int_0^\infty y^2\nu^Q(ds,dy)=m\mu_2^Q A_t.
\end{equation*}

\section{Proofs of the first-order asymptotic results}\label{sec:gamma-first-order}

\noindent\textit{Construction of $Q$ on $\mathcal F_\infty$.}\ We use the canonical space of locally finite marked claim paths with its natural observation filtration. Consider a pure birth process starting at zero with birth rate $\alpha+n$ in state $n$. It is nonexplosive because $\sum_{n\ge0}(\alpha+n)^{-1}=\infty$. We define $Q$ as the law of the process observed at times
\[
 x(t):=m\log\frac{\beta+t}{\beta},
\]
with independent marks of law $F_\gamma$. Since $x'(t)=m/(\beta+t)$, the predictable intensity of $N$ in calendar time is
\begin{equation}\label{eq:q-count-intensity}
 \lambda_t^Q=m\frac{\alpha+N_{t-}}{\beta+t}.
\end{equation}
Here $N_{t-}$ is the count immediately before $t$. Replacing $N_t$ by $N_{t-}$ in the posterior mean leaves its time integral unchanged, since the two counts differ only at claim times. Thus the integrated intensity is $mA_t$.

Relative to the original arrival intensity $(\alpha+N_{t-})/(\beta+t)$ and mark law $F$, the likelihood ratio of the marked history up to a finite time $t$ is
\[
 \exp\{-(m-1)A_t\}
 \prod_{j=1}^{N_t}\left(m\,\frac{e^{\gamma X_j}}m\right)
 =\exp\{\gamma S_t-(m-1)A_t\}=Z_t.
\]
Thus this path law has the finite-time restrictions in \eqref{eq:density}.

\begin{proof}[Proof of Proposition~\ref{prop:clock}]
The posterior mean formula in \eqref{eq:posterior} and $N_t=\widetilde N_t+mA_t$ give $A'_t=(\alpha+\widetilde N_t+mA_t)/(\beta+t)$ for Lebesgue-almost every $t$. Hence,
\[
 \frac{d}{dt}\left(\frac{A_t}{(\beta+t)^m}\right)
 =\frac{\alpha+\widetilde N_t}{(\beta+t)^{m+1}}.
\]

Integrating and using $A_0=0$ proves \eqref{eq:clock-exact}.

We next identify the limit of $C_t$ and its law. Let $t(x)=\beta(e^{x/m}-1)$ be the inverse of $x(t)$. Then $Y_x:=N_{t(x)}$ is the pure birth process used to construct $Q$. Its state probabilities $\pi_n(x):=Q(Y_x=n)$ satisfy the forward equations

\[
 \pi_n'(x)=(\alpha+n-1)\pi_{n-1}(x)-(\alpha+n)\pi_n(x),
\]

with the first term omitted for $n=0$. The solution with initial condition $\pi_0(0)=1$ and $\pi_n(0)=0$ for $n\ge1$ is

\begin{equation*}
 \pi_n(x)=\frac{\Gamma(\alpha+n)}{\Gamma(\alpha)n!}
 e^{-\alpha x}(1-e^{-x})^n,\qquad n=0,1,\ldots,
\end{equation*}

for $x\ge0$, with the value at $x=0,n=0$ taken to be one. Indeed, these probabilities sum to one and satisfy the initial condition and the forward equations. Since $Y$ is nonexplosive, the forward equations and initial condition uniquely determine its state probabilities. Defining $p_t:=(\beta/(\beta+t))^m$, we can write the probability generating function of $N_t$ as
\begin{equation}\label{eq:count-pgf}
 E_Q[z^{N_t}]=\left(\frac{p_t}{1-(1-p_t)z}\right)^\alpha,\quad 0\le z\le1.
\end{equation}
Differentiating \eqref{eq:count-pgf} and letting $z\uparrow1$ gives $E_Q[N_s]=\alpha\{(1+s/\beta)^m-1\}$ at time $s$. Thus $E_Q[A_t]=\int_0^t(\alpha+E_Q[N_s])/(\beta+s)\,ds<\infty$ for each finite $t$. Since $\mu_2^Q<\infty$, the predictable quadratic variations computed in Appendix~\ref{sec:tilt-basic} show that $\widetilde N$ and $L$ are square-integrable $Q$-martingales on every finite time interval.

Define the normalized count process by
\begin{equation}\label{eq:w-definition}
 W_t:=\frac{\alpha+N_t}{(\beta+t)^m}.
\end{equation}
The product rule and \eqref{eq:q-count-intensity} give $dW_t=(\beta+t)^{-m}\,d\widetilde N_t$, so $W$ is a nonnegative local martingale. The expression for $E_Q[N_t]$ above gives $E_Q[W_t]=\alpha/\beta^m=W_0$. Since $W$ is a nonnegative local martingale with constant expectation, it is a true martingale and converges $Q$-almost surely to a finite $W_\infty\ge0$.

To identify the law of $W_\infty$, note that \eqref{eq:count-pgf} gives, for every $s\ge0$,

\[
\begin{aligned}
 E_Q[e^{-sW_t}]
 &=e^{-s\alpha\beta^{-m}p_t}
 \left(\frac{p_t}{1-(1-p_t)e^{-s\beta^{-m}p_t}}\right)^\alpha\\
 &\to(1+s/\beta^m)^{-\alpha},\qquad t\to\infty.
\end{aligned}
\]
Indeed, as $t\to\infty$, $p_t\downarrow0$ and the denominator equals $p_t(1+s/\beta^m)+o(p_t)$. By bounded convergence, the limit on the left is $E_Q[e^{-sW_\infty}]$. Uniqueness of Laplace transforms therefore gives
\[
 W_\infty\overset{Q}{\sim}\Gamma(\alpha,\beta^m).
\]

We next relate this limit to the compensator $A$. The posterior mean formula \eqref{eq:posterior} and the definition of $W$ in \eqref{eq:w-definition} give

\[
 \frac{A_t}{(\beta+t)^m}
 =\frac{1}{(\beta+t)^m}\int_0^t(\beta+s)^{m-1}W_s\,ds.
\]
The integral of the weight is

\[
 \frac{1}{(\beta+t)^m}\int_0^t(\beta+s)^{m-1}\,ds
 =\frac1m\left\{1-\left(\frac{\beta}{\beta+t}\right)^m\right\}.
\]
The right-hand side converges to $1/m$ as $t\to\infty$. Fix a path on which $W_s\to W_\infty$. For every fixed $T>0$ and $t\ge T$,

\[
\begin{aligned}
 &\left|\frac{A_t}{(\beta+t)^m}
 -\frac{W_\infty}{m}\left\{1-\left(\frac{\beta}{\beta+t}\right)^m\right\}\right|\\
 &\quad\le
 \frac{\displaystyle\int_0^T(\beta+s)^{m-1}|W_s-W_\infty|\,ds}{(\beta+t)^m}
 +\frac1m\sup_{s\ge T}|W_s-W_\infty|.
\end{aligned}
\]
Letting first $t\to\infty$ and then $T\to\infty$ makes the right-hand side tend to zero. Hence
\[
 C_t=\frac{A_t}{(\beta+t)^m}\xrightarrow{Q\textnormal{-a.s.}}\frac{W_\infty}{m},\qquad t\to\infty.
\]
Thus $C=W_\infty/m$ has the Gamma distribution $\Gamma(\alpha,m\beta^m)$ under $Q$, proving \eqref{eq:clock-limit} and \eqref{eq:c-law}.

To prove \eqref{eq:conditional-gamma}, we apply the strong Markov property to $Y$ at the transformed stopping time. Under $Q$, $Y$ and the mark sequence $(X_j)_{j\ge1}$ are independent. Put $\mathcal H_x:=\mathcal F_{t(x)}$. Also define $\mathcal H_x^+:=\sigma(Y_s:0\le s\le x)\vee\sigma(X_j:j\ge1)$. Then $\mathcal H_x\subset\mathcal H_x^+$, and the additional information is a mark sequence independent of $Y$. For a fixed mark sequence, the section of any $\mathcal H$-stopping time $S$ is a stopping time for the natural filtration of $Y$, whose law is unchanged. For $S$ finite $Q$-almost surely, apply the usual strong Markov property for almost every mark sequence, integrate over the marks, and condition on $\mathcal H_S$. This gives, for every bounded measurable $f$ and $h\ge0$,
\[
 E_Q[f(Y_{S+h})\mid\mathcal H_S]=(\mathsf P_h f)(Y_S),
\]
where $\mathsf P_h$ is the transition semigroup of $Y$. In particular, for an observed stopping time $U$ finite $Q$-almost surely, $S:=x(U)$ satisfies $\mathcal H_S=\mathcal F_U$. Conditional on $\mathcal F_U$, the process $\alpha+Y_{S+h}$, $h\ge0$, is therefore a pure birth process starting from $\alpha+N_U$ with rate $y$ at state $y$. The preceding Laplace transform calculation for the pure birth process, valid for every positive initial state, gives
\[
 \left(\lim_{h\to\infty}e^{-h}(\alpha+Y_{S+h})\right)\!\mid\mathcal F_U
 \overset{Q}{\sim}\Gamma(\alpha+N_U,1).
\]
Since $W_t\to mC$ $Q$-almost surely as $t\to\infty$, this limit equals $mC(\beta+U)^m$, giving the conditional Gamma law \eqref{eq:conditional-gamma}.
\end{proof}

\begin{proof}[Proof of Proposition~\ref{thm:localization}]
We first prove the strong law $L_t/A_t\to0$ directly.
Equation~\eqref{eq:clock-limit} gives $A_t\to\infty$ $Q$-almost surely. The process $A$ is continuous and increasing, and the martingale decomposition and bracket calculation in Appendix~\ref{sec:tilt-basic} give $L_0=0$ and $\langle L\rangle_t=m\mu_2^Q A_t$. For $n\ge0$, put $\eta_n:=\inf\{t\ge0:A_t\ge2^n\}$. These stopping times are almost surely finite, and the stopped bracket is bounded by $m\mu_2^Q2^n$. Localization and the maximal inequality for square-integrable martingales give, for every $\varepsilon>0$,
\[
 Q\!\left(\sup_{0\le t\le\eta_n}|L_t|>\varepsilon2^n\right)
 \le\frac{4m\mu_2^Q}{\varepsilon^2}2^{-n}.
\]
The bound is summable in $n$. Applying the Borel--Cantelli lemma to a countable sequence $\varepsilon\downarrow0$ gives $2^{-n}\sup_{t\le\eta_n}|L_t|\to0$ $Q$-almost surely. Since $A_t\ge2^{n-1}$ for $\eta_{n-1}\le t\le\eta_n$, it follows that $L_t/A_t\to0$ $Q$-almost surely as $t\to\infty$.
Together with $R_t=aA_t+L_t$ and \eqref{eq:clock-limit}, this yields
\[
 \frac{R_t}{aC(t+\beta)^{m}}\xrightarrow{Q\textnormal{-a.s.}}1,\qquad t\to\infty.
\]

Fix a path on which this convergence holds and $0<C<\infty$. For each $\varepsilon\in(0,1)$, there exists a finite $T$, depending on the chosen path and $\varepsilon$, such that
\[
 (1-\varepsilon)aC(t+\beta)^m\le R_t\le(1+\varepsilon)aC(t+\beta)^m,
 \qquad t\ge T.
\]
Define $t_u^-$ as the time when the upper bounding curve reaches level $u$, and $t_u^+$ as the corresponding time for the lower bounding curve:
\[
\begin{aligned}
 t_u^-&:=\left(\frac{u}{(1+\varepsilon)aC}\right)^{1/m}-\beta,\\
 t_u^+&:=\left(\frac{u}{(1-\varepsilon)aC}\right)^{1/m}-\beta.
\end{aligned}
\]
On the fixed path, there are only finitely many claim arrivals up to the finite time $T$, and each claim size is finite. Hence $R_t\le\sum_{j=1}^{N_T}X_j<\infty$ for $0\le t\le T$, so this path is bounded above on $[0,T]$. Thus, for sufficiently large $u$, no crossing occurs on this interval and $t_u^-\ge T$. For $T\le t<t_u^-$, the upper bound gives $R_t<u$, so $\tau_u\ge t_u^-$. Conversely, the lower bound gives $R_t>u$ for every $t>t_u^+$, implying $\tau_u\le t_u^+$.

Dividing the bounds by $u^{1/m}$ gives, for all sufficiently large $u$,
\[
 ((1+\varepsilon)aC)^{-1/m}-\frac{\beta}{u^{1/m}}
 \le\frac{\tau_u}{u^{1/m}}
 \le((1-\varepsilon)aC)^{-1/m}-\frac{\beta}{u^{1/m}}.
\]
Letting first $u\to\infty$ and then $\varepsilon\downarrow0$ yields $\tau_u/u^{1/m}\to(aC)^{-1/m}$.
\end{proof}

\section{Proof of the Gaussian fluctuation result}\label{sec:gamma-fluctuations}

\begin{proof}[Proof of Proposition~\ref{prop:reference-clt}]
All arguments below are on the canonical marked observation space under the measure $Q$ constructed in Appendix~\ref{sec:gamma-first-order}.
The process $A$ is continuous and strictly increasing, and the bound $A_t\ge\alpha\log(1+t/\beta)$ implies that it tends to infinity as $t\to\infty$. We therefore use its inverse to define $T(s):=A^{-1}(s)$, $\mathcal G_s:=\mathcal F_{T(s)}$, and $\widehat N_s:=N_{T(s)}$. In the marked birth construction, the integrated hazard up to the next arrival is $m$ times the increment of $A$. Thus successive increments of $A$ between claim arrivals are mutually independent and each has an exponential distribution with rate $m$. Their marks are independent with law $F_\gamma$. The transformed process is consequently a homogeneous marked Poisson process relative to $\mathcal G$. Since the original arrival times can be reconstructed recursively from the time-changed interarrival times using $dA_t=(\alpha+N_t)dt/(\beta+t)$ between arrivals, $\mathcal G$ coincides with the natural filtration of the time-changed marked Poisson process. In particular, the transformed risk process is
\[
 \widehat R_s:=R_{T(s)}=\sum_{j\le\widehat N_s}X_j-c_0s.
\]
For a finite $(\mathcal F_t)$-stopping time $U$, $A_U$ is a $(\mathcal G_s)$-stopping time and $\mathcal G_{A_U}=\mathcal F_U$. These facts justify the strong Markov arguments below, including when $U$ depends on claim sizes.

The time change above preserves the overshoot. Thus $D_u$ is the overshoot of the classical compound Poisson risk process with arrival rate $m$, claim size law $F_\gamma$ and premium rate $c_0$. Under $Q$, we have
\begin{equation}\label{eq:renewal-overshoot}
 D_u\xrightarrow{\textnormal{d-}Q} D_\infty,\qquad u\to\infty.
\end{equation}
The same overshoot limit is used by Siegmund \cite{siegmund1975time} in his derivation of a finite-time ruin approximation.

To verify this limit, observe that under $Q$ the claim-epoch increments of the time-changed risk process are independent copies of $J:=X-c_0I$, where $X$ and $I$ are independent, $X$ has law $F_\gamma$, and $I$ is exponential with rate $m$.
The distribution of $J$ is absolutely continuous, with mean $a/m>0$ and finite variance. Thus strict and non-strict passage coincide almost surely for each fixed level $u>0$.
Since passage can occur only at claim epochs, $D_u$ is the overshoot of this random walk above $u$. Let $H_+$ denote its first strict ascending ladder height.
By the strong Markov property at the strict ascending ladder epochs, the successive increases in the running maximum are independent and have the same distribution as $H_+$. Thus the strict ascending ladder heights are the renewal points of a renewal process. Since the first passage above $u$ sets a new record, $D_u$ is its residual lifetime at $u$.
For the residual lifetime limit, see Asmussen and Albrecher \cite{asmussen2010ruin}, Theorem~A1.5(d). In tail form, the overshoot limit stated in Siegmund \cite{siegmund1975time} gives
\begin{equation*}
 Q(D_u>x)\to Q(D_\infty>x)
 =\frac1{E_Q[H_+]}\int_x^\infty Q(H_+>y)\,dy,
 \qquad x\ge0,\qquad u\to\infty.
\end{equation*}
This proves \eqref{eq:renewal-overshoot}. In particular, tightness gives $D_u/\sqrt u\to0$ in $Q$-probability as $u\to\infty$.

The identity $R_{\tau_u}=u+D_u$ connects the centered process evaluated at ruin to the fluctuation in the ruin time through
\begin{equation*}
 aC(\tau_u+\beta)^m-u
 =D_u-\{R_{\tau_u}-aC(\tau_u+\beta)^m\}.
\end{equation*}
We study fluctuations about the first-order scale using a central limit theorem, with a view to a Gaussian approximation for the ruin time distribution. The starting point is the difference corresponding to the ratio limit \eqref{eq:r-first-order}:
\begin{equation*}
 R_t-aC(t+\beta)^m=L_t+a\{A_t-C(t+\beta)^m\}.
\end{equation*}
The second term contains the terminal variable $C$, which is not determined by the observations up to time $t$. To separate the observed fluctuation from the remaining fluctuation in $C$, use the martingale $W_t$ defined in \eqref{eq:w-definition}, whose limit satisfies $W_\infty=mC$. Since $mA_t=N_t-\widetilde N_t$,
\begin{equation*}
 -a\{A_t-C(t+\beta)^m\}
 =\frac am\widetilde N_t+\frac{a\alpha}{m}
 +\frac am(t+\beta)^m(W_\infty-W_t).
\end{equation*}
Here $dW_t=(t+\beta)^{-m}d\widetilde N_t$, so the last difference is the limit of the martingale integrals over $(t,v]$ as $v\to\infty$. This decomposition leads us to combine the two observed martingale terms as
\begin{equation}\label{eq:three-k}
 K_t:=L_t-\frac am\widetilde N_t=R_t-\frac amN_t.
\end{equation}
At $t=\tau_u$, the remaining term, normalized by $\sqrt u$, is
\begin{equation}\label{eq:three-future}
 V_u:=\frac a{m\sqrt u}\{mC(\beta+\tau_u)^m-(\alpha+N_{\tau_u})\}.
\end{equation}
Since $W_\infty=mC$ and $W_{\tau_u}=(\alpha+N_{\tau_u})/(\beta+\tau_u)^m$, we can also write
\[
 V_u=\frac{a(\beta+\tau_u)^m}{m\sqrt u}(W_\infty-W_{\tau_u}).
\]
Using $R_{\tau_u}=u+D_u$, we therefore obtain
\begin{equation}\label{eq:ruin-fluctuation-decomposition}
 \frac{aC(\beta+\tau_u)^m-u}{\sqrt u}
 =-\frac{K_{\tau_u}}{\sqrt u}+V_u+\frac{D_u+a\alpha/m}{\sqrt u}.
\end{equation}
Thus the fluctuation in the ruin time is reduced to a martingale term and a future term governed by the conditional Gamma law \eqref{eq:conditional-gamma}; the overshoot term, normalized by division by $\sqrt u$, converges to zero in $Q$-probability as $u\to\infty$.

For the martingale $K$ defined in \eqref{eq:three-k}, the predictable quadratic variations and covariation obtained in Appendix~\ref{sec:tilt-basic} give
\[
 \langle K\rangle_t=\sigma_K^2A_t,
\]
where $\sigma_K^2:=m\mu_2^Q-2a\mu_1^Q+a^2/m$.
Then $\widehat K_s:=K_{T(s)}$ is a mean-zero square-integrable L\'evy martingale under $Q$ with respect to the filtration $(\mathcal G_s)_{s\ge0}$, with variance $\sigma_K^2s$.

Proposition~\ref{thm:localization} gives $\tau_u\to\infty$ and $(\tau_u+\beta)^m/u\to1/(aC)$ $Q$-almost surely as $u\to\infty$. Combining these limits with $A_t/(\beta+t)^m\to C$ in \eqref{eq:clock-limit}, evaluated along $t=\tau_u$ on the same paths, yields
\[
 \frac{A_{\tau_u}}u\xrightarrow{Q\textnormal{-a.s.}}\frac1a,\qquad u\to\infty.
\]
Similarly, the almost sure limit $N_t/(\beta+t)^m\to mC\ (t\to\infty)$ established in Appendix~\ref{sec:gamma-first-order} gives
\[
 \frac{N_{\tau_u}}u\xrightarrow{Q\textnormal{-a.s.}}\frac ma,\qquad u\to\infty.
\]

We first use $A_{\tau_u}/u\to1/a$ to estimate the error from replacing $A_{\tau_u}$ by the deterministic time $u/a$. Fix $0<\delta<1/a$ and set $\ell_u^-:=u/a-\delta u$, $\ell_u^+:=u/a+\delta u$. Doob's inequality gives
\[
 Q\left(\sup_{\ell_u^-\le s\le \ell_u^+}|\widehat K_s-\widehat K_{\ell_u^-}|>\eta\sqrt u\right)
 \le\frac{8\sigma_K^2\delta}{\eta^2}.
\]
With probability tending to one as $u\to\infty$, $A_{\tau_u}$ lies in this interval. Differences of two values in the interval are bounded by twice this supremum. First let $u\to\infty$, then $\delta\downarrow0$. Consequently,
\begin{equation}\label{eq:tau-local}
 \frac{K_{\tau_u}-\widehat K_{u/a}}{\sqrt u}\xrightarrow{Q}0,\qquad u\to\infty.
\end{equation}
By the marked Poisson representation above, $\widehat K$ has stationary increments independent of the past relative to $\mathcal G$. Using the mean and variance obtained above, we apply the central limit theorem for L\'evy processes to obtain $\widehat K_{u/a}/\sqrt u\xrightarrow{\textnormal{d-}Q}\zeta_1$ as $u\to\infty$, where $\zeta_1$ is a normal random variable with mean zero and variance $\sigma_K^2/a$.

We show that this convergence is mixing relative to $\mathcal F_\infty$. Namely, for every bounded $\mathcal F_\infty$-measurable random variable $H$ and every bounded continuous function $f$,
\[
 E_Q\!\left[Hf\!\left(\frac{\widehat K_{u/a}}{\sqrt u}\right)\right]\to E_Q[H]E_Q[f(\zeta_1)],\qquad u\to\infty.
\]
Here the limiting normal variable is taken to be independent of the original observation sigma-field.

Fix $s_0\ge0$. For $u/a\ge s_0$, the normalized increment $(\widehat K_{u/a}-\widehat K_{s_0})/\sqrt u$ is independent of $\mathcal G_{s_0}$. Its difference from $\widehat K_{u/a}/\sqrt u$ is due to the initial term $\widehat K_{s_0}/\sqrt u$, for which
\[
 E_Q\!\left[\left|\frac{\widehat K_{s_0}}{\sqrt u}\right|^2\right]=\frac{\sigma_K^2s_0}{u}\to0,\qquad u\to\infty.
\]
Thus Slutsky's theorem gives $\{\widehat K_{u/a}-\widehat K_{s_0}\}/\sqrt u\xrightarrow{\textnormal{d-}Q}\zeta_1$ ($u\to\infty$). For every bounded $\mathcal G_{s_0}$-measurable $H_0$ and $z\in\mathbb R$, independence yields
\[
 E_Q[H_0e^{iz(\widehat K_{u/a}-\widehat K_{s_0})/\sqrt u}]=E_Q[H_0]E_Q[e^{iz(\widehat K_{u/a}-\widehat K_{s_0})/\sqrt u}].
\]
Using $|e^{ix}-e^{iy}|\le|x-y|$, the boundedness of $H_0$, and the Cauchy--Schwarz inequality together with the second moment estimate above, we obtain
\[
 \left|E_Q[H_0e^{iz\widehat K_{u/a}/\sqrt u}]-E_Q[H_0e^{iz(\widehat K_{u/a}-\widehat K_{s_0})/\sqrt u}]\right|\le\|H_0\|_\infty |z|\sqrt{\frac{\sigma_K^2s_0}{u}}.
\]
For fixed $s_0$, the right-hand side tends to zero as $u\to\infty$. Consequently,
\[
 E_Q[H_0e^{iz\widehat K_{u/a}/\sqrt u}]\to E_Q[H_0]\exp\!\left(-\frac{\sigma_K^2z^2}{2a}\right),\qquad u\to\infty.
\]

Each $T(s)$ is a finite $(\mathcal F_t)$-stopping time, so $\mathcal G_s=\mathcal F_{T(s)}\subset\mathcal F_\infty$. Conversely, for $\mathcal A\in\mathcal F_t$ and $n\ge1$, we have $\mathcal A\cap\{t\le T(n)\}\in\mathcal F_{T(n)}=\mathcal G_n$. Since $T(n)\to\infty$ as $n\to\infty$, these events increase to $\mathcal A$. Hence $\mathcal G_\infty:=\sigma(\bigcup_{s\ge0}\mathcal G_s)=\mathcal F_\infty$ up to $Q$-null sets. For bounded $\mathcal F_\infty$-measurable $H$, put
\[
 H_{s_0}:=E_Q[H\mid\mathcal G_{s_0}].
\]
Since $H$ is bounded and $\sigma(\bigcup_{n\ge1}\mathcal G_n)=\mathcal F_\infty$ up to $Q$-null sets, the uniformly integrable martingale $E_Q[H\mid\mathcal G_n]$ converges to $H$ in $L^1(Q)$ by Jacod and Shiryaev \cite{jacod2013limit} (see Theorem~I.1.42(a)--(b)). For real $s_0\ge n$, the tower property and the $L^1$ contraction property give $\|H_{s_0}-H\|_{L^1(Q)}\le 2\|H_n-H\|_{L^1(Q)}$. Consequently,
\[
 H_{s_0}\xrightarrow{L^1(Q)}H,\qquad s_0\to\infty.
\]
Since $E_Q[H_{s_0}]=E_Q[H]$, the fixed-$s_0$ result implies
\[
\begin{aligned}
 &\limsup_{u\to\infty}\left|E_Q[He^{iz\widehat K_{u/a}/\sqrt u}]-E_Q[H]\exp\!\left(-\frac{\sigma_K^2z^2}{2a}\right)\right|\\
 &\qquad\le E_Q[|H-H_{s_0}|].
\end{aligned}
\]
Letting $s_0\to\infty$ after $u\to\infty$ proves
\[
 E_Q[He^{iz\widehat K_{u/a}/\sqrt u}]\to E_Q[H]\exp\!\left(-\frac{\sigma_K^2z^2}{2a}\right),\qquad u\to\infty.
\]
For bounded $H\ge0$ with $E_Q[H]>0$, apply the continuity theorem for characteristic functions under the probability measure with density $H/E_Q[H]$. This proves the assertion for bounded continuous $f$. For general bounded real $H$, apply the result to its positive and negative parts. The corresponding identities for complex $H$ follow by taking real and imaginary parts. We have therefore proved
\[
 \frac{\widehat K_{u/a}}{\sqrt u}
 \xrightarrow{\mathcal G_\infty\textnormal{-mixing},Q}\zeta_1,\qquad u\to\infty.
\]
Since $\mathcal G_\infty$ and $\mathcal F_\infty$ coincide up to $Q$-null sets, this convergence is also $\mathcal F_\infty$-mixing.

By \eqref{eq:tau-local}, $(K_{\tau_u}-\widehat K_{u/a})/\sqrt u\to0$ in $Q$-probability as $u\to\infty$. For every $z\in\mathbb R$, the difference of the corresponding exponentials converges to zero in probability as $u\to\infty$ and is bounded by two, so
\[
 E_Q[|e^{izK_{\tau_u}/\sqrt u}-e^{iz\widehat K_{u/a}/\sqrt u}|]\to0,\qquad u\to\infty.
\]
Thus $K_{\tau_u}/\sqrt u$ has the same $\mathcal F_\infty$-mixing limit. Since $C$ is $\mathcal F_\infty$-measurable, taking $H=e^{irC}$ gives, for $r,z\in\mathbb R$,
\[
\begin{aligned}
 E_Q[e^{irC+izK_{\tau_u}/\sqrt u}]&=E_Q[e^{irC+iz\widehat K_{u/a}/\sqrt u}]+o(1)\\
 &\to E_Q[e^{irC}]\exp\!\left(-\frac{\sigma_K^2z^2}{2a}\right),\qquad u\to\infty.
\end{aligned}
\]
The continuity theorem therefore gives
\begin{equation}\label{eq:tau-past}
 (C,K_{\tau_u}/\sqrt u)\xrightarrow{\textnormal{d-}Q}(C,\zeta_1),\qquad u\to\infty.
\end{equation}
The limiting variable $\zeta_1$ is independent of $C$ and has the normal distribution with mean zero and variance $\sigma_K^2/a$.

By the conditional Gamma law in Proposition~\ref{prop:clock}, given $\mathcal F_{\tau_u}$, the variable $mC(\beta+\tau_u)^m$ has a Gamma distribution with shape $\alpha+N_{\tau_u}$ and rate one. The variable $V_u$ is obtained by centering this variable at its conditional mean and rescaling on the $\sqrt u$ scale. Put $k_u:=\alpha+N_{\tau_u}$. For every $z\in\mathbb R$,
\begin{equation}\label{eq:three-future-cf}
 E_Q[e^{izV_u}\mid\mathcal F_{\tau_u}]
 =e^{-iza k_u/(m\sqrt u)}(1-iza/(m\sqrt u))^{-k_u}
 \xrightarrow{L^1(Q)} e^{-z^2a/(2m)},\qquad u\to\infty.
\end{equation}
Indeed, $k_u/u\to m/a$ $Q$-almost surely as $u\to\infty$. Expanding the logarithm yields cancellation of the linear term and leaves a remainder of $O(k_u u^{-3/2})=o(1)$ in probability as $u\to\infty$. The conditional characteristic functions are bounded by one, which upgrades convergence in probability to $L^1$. Thus the difference in \eqref{eq:three-future-cf} still converges to zero in $L^1(Q)$ after multiplication by any uniformly bounded $\mathcal F_{\tau_u}$-measurable factor, even one depending on $u$.

We now establish joint mixing convergence of the two terms. Fix $s,z\in\mathbb R$. For a deterministic time $T\ge0$ and bounded $\mathcal F_\infty$-measurable $H$, put $H_T^{\mathcal F}:=E_Q[H\mid\mathcal F_T]$. Since $\sigma(\bigcup_{n\ge1}\mathcal F_n)=\mathcal F_\infty$, the result of Jacod and Shiryaev \cite{jacod2013limit} (see Theorem~I.1.42(a)--(b)) gives $H_n^{\mathcal F}\to H$ in $L^1(Q)$. The same $L^1$ contraction argument used above for $H_{s_0}$ extends this convergence to real $T\to\infty$. The factor $H_T^{\mathcal F}\mathbf1_{\{\tau_u\ge T\}}e^{isK_{\tau_u}/\sqrt u}$ is bounded and $\mathcal F_{\tau_u}$-measurable. For fixed $T$, apply \eqref{eq:three-future-cf} to this factor to separate the limiting characteristic function of $V_u$. Since $Q(\tau_u<T)\to0$ as $u\to\infty$, the indicator can then be removed with an $o(1)$ error. The mixing convergence of $K_{\tau_u}/\sqrt u$, applied with the fixed bounded variable $H_T^{\mathcal F}$, gives the limit of the remaining expectation. Finally let $T\to\infty$ and use the $L^1$ approximation to obtain
\[
 E_Q[He^{isK_{\tau_u}/\sqrt u+izV_u}]
 \to E_Q[H]\exp\{-s^2\sigma_K^2/(2a)-z^2a/(2m)\},\qquad u\to\infty.
\]
Applying the continuity theorem under the weighted probability measures as above gives
\[
 \left(\frac{K_{\tau_u}}{\sqrt u},V_u\right)
 \xrightarrow{\mathcal F_\infty\textnormal{-mixing},Q}(\zeta_1,\zeta_2),
 \qquad u\to\infty.
\]
Here $\zeta_1$ and $\zeta_2$ are independent normal random variables with mean zero and variances $\sigma_K^2/a$ and $a/m$, respectively. Finally, using \eqref{eq:ruin-fluctuation-decomposition}, the convergence $D_u/\sqrt u\to0$ in $Q$-probability as $u\to\infty$, and $\operatorname{Var}(-\zeta_1+\zeta_2)=\sigma_K^2/a+a/m=\sigma^2$, Slutsky's argument proves Proposition~\ref{prop:reference-clt}.
\end{proof}

\section{Proof of Theorem~\ref*{thm:gamma-main}}\label{sec:gamma-return}

\begin{proof}[Proof of Proposition~\ref{prop:return}]
On the observation sigma-field at each finite time $s$, the density of $P$ with respect to $Q$ is $Z_s^{-1}$, and this inverse density process is a $Q$-martingale. Optional sampling at the bounded stopping time $\tau_u\wedge t$ gives $P(\tau_u\le t)=E_Q[Z_{\tau_u\wedge t}^{-1}\mathbf1_{\{\tau_u\le t\}}]$. On $\{\tau_u\le t\}$, we have $R_{\tau_u}=u+D_u$, so $Z_{\tau_u\wedge t}^{-1}=Z_{\tau_u}^{-1}=e^{-\gamma(u+D_u)}$. This proves \eqref{eq:return}.
\end{proof}

\begin{proof}[Proof of Proposition~\ref{prop:three-stage}]
We retain the time change of Appendix~\ref{sec:gamma-fluctuations} and the notation $K$ and $V_u$ from \eqref{eq:three-k} and \eqref{eq:three-future}, respectively. Using the overshoot limit \eqref{eq:renewal-overshoot}, we follow the cutoff argument used by Asmussen and Albrecher \cite{asmussen2010ruin} (see Chapter~V, Proposition~4.4) in their proof of Stam's lemma to separate the overshoot from the fluctuations accumulated before passage of a slightly lower level.
To separate the overshoot from the fluctuations, choose a deterministic sequence $h_u$ satisfying $h_u\to\infty$ and $h_u=o(\sqrt u)$ as $u\to\infty$, and set $\rho_u:=\tau_{u-h_u}$.
Taking $h_u$ to infinity on a scale smaller than $\sqrt u$ allows us to treat the fluctuation accumulated up to $\rho_u$ in the same way as the fluctuation at ruin, while separating the subsequent overshoot. Indeed, $K_{\tau_u}-K_{\rho_u}$ is negligible on the $\sqrt u$ scale, whereas the remaining distance to the ruin level at $\rho_u$ tends to infinity in $Q$-probability, allowing us to apply the renewal limit to the conditional overshoot distribution.

Since $\rho_u=\tau_{u-h_u}$ and $h_u/u\to0$ ($u\to\infty$),
\[
 \frac{A_{\rho_u}}u
 =\frac{A_{\tau_{u-h_u}}}{u-h_u}\frac{u-h_u}{u}
 \xrightarrow{Q\textnormal{-a.s.}}\frac1a,\qquad u\to\infty.
\]
The same argument based on Doob's inequality as in \eqref{eq:tau-local} therefore gives the first convergence below. Combining it with \eqref{eq:tau-local} gives the second:
\begin{equation*}
 \frac{K_{\rho_u}-\widehat K_{u/a}}{\sqrt u}\xrightarrow{Q}0,\qquad u\to\infty.
\end{equation*}
\begin{equation*}
 \frac{K_{\tau_u}-K_{\rho_u}}{\sqrt u}\xrightarrow{Q}0,\qquad u\to\infty.
\end{equation*}
By \eqref{eq:tau-past}, the second convergence and Slutsky's theorem,
\begin{equation}\label{eq:three-past}
 (C,K_{\rho_u}/\sqrt u)\xrightarrow{\textnormal{d-}Q}(C,\zeta_1),\qquad u\to\infty.
\end{equation}
Here $\zeta_1$ is independent of $C$ and has the normal distribution with mean zero and variance $\sigma_K^2/a$.

For bounded continuous $f$ on $[0,\infty)$, put $H_f(x):=E_Q[f(D_x)]$. By the strong Markov property of the time-changed process, the conditional expectation $E_Q[f(D_u)\mid\mathcal F_{\rho_u}]$ equals $f(D_{u-h_u}-h_u)$ on $\{D_{u-h_u}>h_u\}$ and $H_f(h_u-D_{u-h_u})$ on $\{D_{u-h_u}\le h_u\}$.
The residual level $h_u-D_{u-h_u}$ is $\mathcal F_{\rho_u}$-measurable, and the increments of the time-changed process after $A_{\rho_u}$ are independent of $\mathcal F_{\rho_u}$, so when the residual level is nonnegative we can hold it fixed and average over those increments.

Tightness of $D_{u-h_u}$ under $Q$ implies that $Q(D_{u-h_u}>h_u)\to0$ and that the residual level $h_u-D_{u-h_u}$ tends to infinity in $Q$-probability. The renewal limit and boundedness of $f$ therefore give
\begin{equation}\label{eq:stam-conditional}
 E_Q[f(D_u)\mid\mathcal F_{\rho_u}]
 \xrightarrow{L^1(Q)} E_Q[f(D_\infty)],\qquad u\to\infty.
\end{equation}
Equality of the two levels is harmless with the strict crossing convention; it also has probability zero here. This step corresponds to the conditional expectation calculation in the proof of Stam's lemma by Asmussen and Albrecher \cite{asmussen2010ruin} (see Chapter~V, Proposition~4.4). To account for the future information in $C$, we combine this step with the estimate \eqref{eq:three-future-cf} derived from the conditional Gamma law.

Splitting $K_{\tau_u}=K_{\rho_u}+(K_{\tau_u}-K_{\rho_u})$ in \eqref{eq:ruin-fluctuation-decomposition}, we obtain
\begin{equation}\label{eq:three-identity}
\begin{aligned}
 \frac{aC(\beta+\tau_u)^m-u}{\sqrt u}
 ={}&-\frac{K_{\rho_u}}{\sqrt u}
 -\frac{K_{\tau_u}-K_{\rho_u}}{\sqrt u}\\
 &+V_u+\frac{D_u+a\alpha/m}{\sqrt u}.
\end{aligned}
\end{equation}
The four terms on the right describe, respectively, the martingale fluctuation accumulated up to $\rho_u$, its increment from $\rho_u$ to ruin, the remaining fluctuation in $C$ given $\mathcal F_{\tau_u}$, and the overshoot together with a constant correction. The second and fourth terms tend to zero in $Q$-probability. The first and third terms have Gaussian limits. The unscaled overshoot $D_u$ remains relevant through the weight $e^{-\gamma D_u}$ in \eqref{eq:return}.

We establish the joint limit using the conditional characteristic function estimate \eqref{eq:three-future-cf}, the cutoff estimate \eqref{eq:stam-conditional}, and the joint weak limit \eqref{eq:three-past}, in that order.

The variable $C_{\rho_u}$ is $\mathcal F_{\rho_u}$-measurable and converges $Q$-almost surely to $C$. For real $r,b,c,z$, apply \eqref{eq:three-future-cf} first to
\[
 H_u:=\exp\{irC_{\rho_u}+ibK_{\rho_u}/\sqrt u+icD_u\}.
\]
Here $H_u$ is $\mathcal F_{\tau_u}$-measurable and $|H_u|=1$, so the difference in \eqref{eq:three-future-cf} still converges to zero in $L^1(Q)$ after multiplication by $H_u$. Next, since $e^{irC_{\rho_u}+ibK_{\rho_u}/\sqrt u}$ is $\mathcal F_{\rho_u}$-measurable,
\[
 E_Q[H_u]
 =E_Q\!\left[
 e^{irC_{\rho_u}+ibK_{\rho_u}/\sqrt u}
 E_Q[e^{icD_u}\mid\mathcal F_{\rho_u}]
 \right].
\]
By \eqref{eq:stam-conditional} and $|e^{irC_{\rho_u}+ibK_{\rho_u}/\sqrt u}|=1$,
\[
 E_Q[H_u]
 =E_Q\!\left[e^{irC_{\rho_u}+ibK_{\rho_u}/\sqrt u}\right]
 E_Q[e^{icD_\infty}]+o(1).
\]
Finally, applying \eqref{eq:three-past} gives
\[
 E_Q[H_ue^{izV_u}]
 \to E_Q[e^{irC}]\,e^{-b^2\sigma_K^2/(2a)}
 E_Q[e^{icD_\infty}]\,e^{-z^2a/(2m)},\qquad u\to\infty.
\]
Replacing $C_{\rho_u}$ by $C$ in this bounded characteristic-function factor costs $o(1)$ by bounded convergence. Hence
\begin{equation*}
 (C,K_{\rho_u}/\sqrt u,D_u,V_u)
 \xrightarrow{\textnormal{d-}Q}(C,\zeta_1,D_\infty,\zeta_2),\qquad u\to\infty,
\end{equation*}
where the four components of the limiting vector are mutually independent and $\zeta_2$ has the normal distribution with mean zero and variance $a/m$.

Since $\operatorname{Var}(-\zeta_1+\zeta_2)=\sigma_K^2/a+a/m=\sigma^2$, the random variable $\zeta:=(-\zeta_1+\zeta_2)/\sigma$ has the standard normal distribution.

The joint weak limit in Proposition~\ref{prop:three-stage} now follows from the decomposition \eqref{eq:three-identity} and the negligibility of the second and fourth terms established above. The weighted factorization follows by applying this joint limit to the bounded continuous functions $e^{-\gamma d}f(c,g)$ and $f(c,g)$.
\end{proof}

\begin{proof}[Proof of Theorem~\ref{thm:gamma-main}]
Let $t_u/u^{1/m}\to d\in(0,\infty)$ and $C^*:=1/(ad^m)$. Proposition~\ref{thm:localization} gives $\tau_u/u^{1/m}\to(aC)^{-1/m}$ $Q$-almost surely. Outside $\{C=C^*\}$, this limit differs from $d$. Since $Q(C=C^*)=0$, as $u\to\infty$,
\[
 \mathbf1_{\{\tau_u\le t_u\}}-\mathbf1_{\{C>C^*\}}
 \xrightarrow{Q\textnormal{-a.s.}}0.
\]
The joint limit of $(C,D_u)$, with bounded continuous approximations to $\mathbf1_{\{C>C^*\}}$, and \eqref{eq:return} therefore imply
\begin{equation}\label{eq:three-first-order}
 e^{\gamma u}P(\tau_u\le t_u)\to
 \kappa_\gamma Q(C>C^*).
\end{equation}
For fixed $u>0$ and deterministic $t_u$, define the deterministic function $z_u:(0,\infty)\to\mathbb R$ by
\begin{equation*}
 z_u(c):=\frac{ac(t_u+\beta)^{m}-u}{\sigma\sqrt u},\qquad c>0.
\end{equation*}
Evaluating this function at the random variable $C$ gives $z_u(C)$.
Since $\Phi\{z_u(C)\}\to\mathbf1_{\{C>C^*\}}$ $Q$-almost surely, the bounded convergence theorem and comparison with \eqref{eq:three-first-order} yield
\begin{equation*}
 e^{\gamma u}P(\tau_u\le t_u)-\kappa_\gamma E_Q[\Phi\{z_u(C)\}]
 \to0,\qquad u\to\infty.
\end{equation*}

Combining \eqref{eq:three-first-order} and this result with $e^{\gamma u}\psi_\infty(u)\to\kappa_\gamma>0$ yields \eqref{eq:gamma-main-leading} and \eqref{eq:gamma-main-gaussian}, respectively.
\end{proof}

\begin{samepage}
\section*{Declaration of generative AI and AI-assisted technologies in the manuscript preparation process}
During the preparation of this manuscript, the authors used OpenAI tools (ChatGPT and Codex) to assist with manuscript organization, support the implementation and visualization of the numerical experiments, and improve the clarity and readability of the text, including the mathematical proofs. The AI translation tool \emph{Readable} was also used to facilitate the reading of relevant literature.

After using these tools, the authors reviewed and edited the content as necessary and take full responsibility for the content of the published article.
\end{samepage}

\clearpage
\begingroup
\small

\urlstyle{same}

\endgroup
\end{document}